\documentclass[11pt]{article}

\usepackage{amsmath,amssymb,amsthm}
\usepackage{mathtools}
\usepackage{geometry}
\usepackage{graphicx}
\usepackage{hyperref}
\usepackage{enumitem}
\usepackage{caption}
\usepackage{xcolor}
\usepackage{microtype}
\usepackage{titlesec}
\usepackage{fancyhdr}
\usepackage{setspace}

\hypersetup{colorlinks=true,linkcolor=blue,citecolor=blue,urlcolor=blue}

\definecolor{sectionblue}{RGB}{31,73,125}
\definecolor{rulegray}{RGB}{180,180,180}

\titleformat{\section}
  {\normalfont\large\bfseries\color{sectionblue}}
  {\thesection.}{0.6em}{}
  [\vspace{0.25ex}{\color{rulegray}\titlerule[0.6pt]}]
\titleformat{\subsection}
  {\normalfont\normalsize\bfseries\color{sectionblue}}
  {\thesubsection}{0.5em}{}
\titlespacing*{\section}{0pt}{1.4ex plus 1ex minus .2ex}{1.1ex plus .2ex}
\titlespacing*{\subsection}{0pt}{1.2ex plus 1ex minus .2ex}{0.7ex plus .2ex}

\theoremstyle{plain}
\newtheorem{theorem}{Theorem}[section]
\newtheorem{lemma}[theorem]{Lemma}
\newtheorem{proposition}[theorem]{Proposition}

\theoremstyle{definition}

\newtheorem{remark}[theorem]{Remark}

\setlist{leftmargin=2.2em,itemsep=0.25em,topsep=0.35em,parsep=0pt}
\renewenvironment{abstract}
 {\begin{center}\small\bfseries\color{sectionblue}Abstract\end{center}
  \vspace{-0.4em}\small\itshape}
 {\par\vspace{0.8em}\normalfont}

\allowdisplaybreaks[2]
\hypersetup{pdftitle={Nonradial solutions of the three-dimensional nonlinear scalar field equation under the Berestycki--Lions conditions},pdfauthor={Kaimin Teng and Zhen Wang}}
\begin{document}

\title{\vspace{-1.2em}\bfseries\large Nonradial solutions of the three-dimensional nonlinear scalar field equation under the Berestycki--Lions conditions}

\author{\normalsize
Kaimin Teng$^{1*}$ \quad Zhen Wang$^{2}$}

\date{}

\maketitle

\vspace{-2.2em}

\begin{center}
\small
$^{1}$Department of Mathematics, Taiyuan University of Technology,
Taiyuan 030024, Shanxi, People's Republic of China\\[1.5mm]
$^{2}$School of Mathematical Sciences and LPMC, Nankai University,
Tianjin 300071, People's Republic of China\\[2mm]
$^{*}$E-mail address: tengkaimin2013@163.com
(K. Teng, corresponding author)\\[1mm]
E-mail address: lrjwz89757@163.com (Z. Wang)
\end{center}
\begin{abstract}
In this paper, we investigate the nonradial sign-changing solutions to the nonlinear scalar field equation
\[
 -\Delta u=g(u)\quad\text{in }\mathbb R^3,\qquad u\in H^1(\mathbb R^3),
\]
where $g$ is continuous and odd and satisfies the positive-mass Berestycki--Lions conditions.
For every sufficiently large $T$, there are at least $CT$ geometrically distinct solutions with energy in $[T,2T]$.
Moreover, for each $p>0$ and integer $h\ge1$, this energy range contains at least
$C_{p,h}T/\log T$ pairwise disjoint intervals of length $T^{-p}$, each containing the energies of at least $h$ geometrically distinct solutions.
The proofs rely on a local minimax construction yielding solutions with $k(m+1)$ positive peaks and $k$ negative peaks.
We estimate the stress across Voronoi faces and control the error in the energy uniformly with respect to both integers $k$ and $m$.
The argument requires neither uniqueness nor nondegeneracy of the ground state.
\end{abstract}



\section{Introduction}
\label{sec:intro}

\qquad In this paper, we study the existence of nonradial solutions to the following nonlinear scalar field equation
\begin{equation}\label{eq:1.1}
-\Delta u=g(u)\quad\text{in }\mathbb R^3,\qquad u\in H^1(\mathbb R^3),
\end{equation}
under the following positive-mass assumptions introduced by Berestycki and Lions \cite{BL1,BL2}:
\begin{enumerate}[label=$(g_{\arabic*})$,start=0,leftmargin=3.1em]
\item $g:\mathbb R\to\mathbb R$ is continuous and odd,
\item $-\infty<\displaystyle\liminf_{s\to0}\frac{g(s)}s
 \le \displaystyle\limsup_{s\to0}\frac{g(s)}s<0$,
\item $\displaystyle\limsup_{s\to+\infty}\frac{g(s)}{s^5}\le0$,
\item $G(\zeta)>0$ for some $\zeta>0$, where $G(s)=\int_0^s g(t)\,dt$.
\end{enumerate}
Equation \eqref{eq:1.1} describes the propagation of solitons, i.e.\ nontrivial solitary wave solutions $\psi(x,t)=u(x)e^{-i\omega t}$ of the time-dependent nonlinear Schr\"odinger equation, and appears e.g.\ in nonlinear optics or in the study of Bose--Einstein condensates. The general conditions $(g_0)$--$(g_3)$ can model a wide range of nonlinear phenomena, e.g.\ the Kerr effect, the dual power law nonlinearity or the saturation effect arising in nonlinear optics.

Firstly, the aim of this paper is to give a positive answer to the problem posed by Berestycki and Lions \cite{BL1,BL2} in 1983 concerning the existence and multiplicity of nonradial solutions to \eqref{eq:1.1}. In particular, we address two questions: how many nonradial solutions have energy in a prescribed interval and how close their energies can be. Here and below, a solution is called nonradial if it is radial about no point, and two solutions $u$ and $v$ are regarded as equivalent if $v(x)=\pm u(Ox+y)$ for some $O\in O(3)$ and $y\in\mathbb R^3$.

Recall that, under the corresponding positive-mass hypotheses in dimension $N\ge3$, Berestycki and Lions
\cite{BL1,BL2} proved the existence of a positive ground state and the existence of infinitely many radial solutions. It is well known that a key ingredient in the radial problem is the compact embedding
\[
 H^1_{\rm rad}(\mathbb R^N)\hookrightarrow L^q(\mathbb R^N),
 \qquad 2<q<\frac{2N}{N-2},
\]
due to Strauss \cite{Strauss} and Lions \cite{Lions}.
Moreover, Jeanjean and Tanaka \cite{JT} characterized the least energy as a mountain pass value.
Hirata, Ikoma and Tanaka \cite{HIT} obtained radial multiplicity by means of a symmetric mountain pass argument.
The symmetry and monotonicity of least energy solutions were studied by
Byeon, Jeanjean and Mari\c{s} \cite{BJM}.

Berestycki and Lions \cite[Section~10.8]{BL2} also posed the problem of whether nonradial solutions exist and, if so, how many there are up to rotations.
For $N=4$ and $N\ge6$, Bartsch and Willem \cite{BW} exploited antisymmetry under the interchange of two orthogonal blocks to obtain infinitely many nonradial solutions under additional growth assumptions such as the Ambrosetti--Rabinowitz condition. Under the Berestycki--Lions conditions, Mederski \cite{Mederski} proved the existence of a nonradial solution for every $N\ge4$, as well as infinite multiplicity when $N-2M=1$ (in particular, for $N=5$), by minimizing the energy functional on the Pohozaev constraint. Jeanjean and Lu \cite{JL} recovered these multiplicity results by means of a monotonicity argument and profile decomposition.
In dimension five, Ji and Luo \cite{JiLuo} obtained infinitely many nonradial solutions by exploiting the conjugation action of $SO(3)$ on the space of real symmetric traceless $3\times3$ matrices.

For related elliptic equations, Lorca and Ubilla \cite{LU} studied sign-changing solutions with spatially dependent coefficients.
Lu and Liu \cite{LuLiu} used an additional spatial dimension to investigate the scalar field equation. We also refer to Lu \cite{Lu} for the $p$-Laplacian case and to Shi and Yang \cite{ShiYang} for nonlinearities with infinite negative slope at zero.
Zhu and Yang \cite{ZY} established a lower bound on the number of nonspherical solutions which tends to infinity with the dimension.

In dimension three, there is no room for two orthogonal blocks of dimension at least two.
An alternative approach is to prescribe a finite symmetry group and construct solutions with many peaks.
Musso, Pacard and Wei \cite{MPW} combined a polygonal arrangement of peaks with a Lyapunov--Schmidt reduction under a $C^1$ assumption on $g$, as well as uniqueness and nondegeneracy assumptions on the ground state.
Ao, Musso and Wei \cite{AMW} studied the nondegeneracy of the resulting solutions for a power nonlinearity.
For problems with a varying potential, local variational methods have also been developed to find multipeak solutions. For instance, Byeon and Tanaka \cite{BT} constructed semiclassical standing waves with peaks clustering near a local maximum of the potential. For further multiplicity results involving nonconstant potentials, we refer to \cite{CMP,LLT}.

When this paper was completed, we learned that Jing, Liu and Liu \cite[Theorem~1.1]{JLL} obtained infinitely many geometrically distinct nonradial sign-changing bound states with energies tending to infinity in every dimension $N\ge2$. Their hypotheses allow nonodd nonlinearities, with $G$ positive at some point on each side of zero and with dimension-dependent growth at infinity. Their construction varies the field and the centers simultaneously, using the interactions of neighboring peaks to locate the centers.
In particular, the existence assertion of Theorem~\ref{thm:1.1} below also follows from their result.
Here we retain oddness in dimension three and estimate the number of solutions in both large and small energy intervals.
Our quantitative result is Theorem~\ref{thm:1.2}.

For $v\in H^1(\mathbb R^3)$ with $G(v)\in L^1(\mathbb R^3)$, the energy functional corresponding to \eqref{eq:1.1} is given by
\begin{equation}\label{eq:1.2}
J(v)=\frac12\int_{\mathbb R^3}|\nabla v|^2\,dx-\int_{\mathbb R^3}G(v)\,dx.
\end{equation}
Since $(g_2)$ is one-sided, we first truncate $g$ as in Section~\ref{sec:truncation}.
The resulting functional is defined on the whole of $H^1(\mathbb R^3)$ and coincides with \eqref{eq:1.2} on the solutions obtained below.

\begin{theorem}\label{thm:1.1}
Suppose that $g$ satisfies $(g_0)$--$(g_3)$. Then \eqref{eq:1.1} admits a sequence of sign-changing nonradial weak solutions $u_j\in H^1(\mathbb R^3)$ such that
\[
0<J(u_j)<J(u_{j+1}),\qquad
\lim_{j\to\infty}J(u_j)=+\infty.
\]
In particular, these solutions are pairwise geometrically distinct.
\end{theorem}

\begin{theorem}\label{thm:1.2}
Under the assumptions of Theorem~\ref{thm:1.1}, there exists $C>0$ such that, for all sufficiently large $T$, equation \eqref{eq:1.1} has at least $CT$ geometrically distinct sign-changing nonradial solutions with energy in $[T,2T]$. Moreover, for every $p>0$ and every integer $h\ge1$, there exists $C_{p,h}>0$ such that, for all sufficiently large $T$, there are at least $C_{p,h}T/\log T$ pairwise disjoint intervals of length $T^{-p}$ contained in $[T,2T]$, each containing the energies of at least $h$ geometrically distinct solutions of the same type.
\end{theorem}

The distinction between counting solutions and counting energy values is essential here.
In the polygonal configuration of \cite{JLL,MPW}, we vary the number $k$ of rays and the number $m+1$ of positive peaks on each ray, subject to \eqref{eq:2.1}.
Each outer edge carries one negative peak. Let $c$ denote the ground-state energy of the truncated problem.
For every fixed $p>0$, suitable choices of the separation and of the range of $m/k$ yield
\[
 M=k(m+2),\qquad J(u_{k,m})=cM+o(M^{-p})
\]
uniformly over the admissible pairs as $m\to\infty$.
For a fixed $\theta>0$, the sets $\{u_{k,m}>\theta\}$ and $\{u_{k,m}<-\theta\}$ have
$k(m+1)$ and $k$ components, respectively. These counts recover $(k,m)$ even after a change of sign.
Different admissible factorizations of $M$ give different solutions in the same short interval about $cM$, whose energies may coincide.

The polygonal symmetry leaves radial functions in the invariant space and permits pairs of peaks to escape in opposite directions along the axis. In order to overcome this difficulty, we localize both the centers and the field. Consider the truncated energy:
\begin{equation}\label{eq:scaling}
J(v(\cdot/t))
=\frac t2\int_{\mathbb R^3}|\nabla v|^2\,dx
-t^3\int_{\mathbb R^3}G(v)\,dx,\qquad t>0 .
\end{equation}
We maximize with respect to one dilation parameter per orbit and use two penalties to control translations and changes of scale.
The reduced functional $\widehat E$ has a local minimax value
\[
 c_m=\inf_{\Psi\in\mathcal A}
 \sup_{\substack{x\in Q_m\\\pi\Psi(x)\in\operatorname{int}Q_m}}
 \widehat E(\Psi(x)),\qquad |c_m-Mc|\le CMe^{-bL},
\]
where $L=L_0\log m$, $\pi$ denotes the projection onto the position coordinates, and the maps in $\mathcal A$ satisfy the face conditions \eqref{eq:4.6}.
A quadratic partition of unity yields the lower bound, while the upper bound follows from truncated ground states.

As in \cite{JLL}, the ratio $g(t)/t$ need not have a limit at zero, and therefore the interactions must be estimated without a prescribed asymptotic expansion of the profiles.
In dimension three we compare the radial tails by means of $rw(r)$ and compute the derivative with respect to the positions by integrating the stress over Voronoi faces.
For motions preserving the direction of a segment, the tangential flux cancels when the two contributions from the common face are paired.
This permits a single descent direction at the intersections of faces of the parameter box.

The paper is organized as follows. In Section~\ref{sec:symmetry} we describe the configuration of peaks. In Section~\ref{sec:variational} we prove the localization and compactness estimates.
Section~\ref{sec:proof11} contains the minimax argument and the proofs of Theorems~\ref{thm:1.1} and~\ref{thm:1.2}.
Finally, Appendices~\ref{app:A} and~\ref{app:B} are devoted to the interaction estimates and the boundary descent criterion.
Throughout the paper, $\|\cdot\|_q$ denotes the $L^q(\mathbb R^3)$ norm and $\|\cdot\|_{H^1}$ denotes the $H^1(\mathbb R^3)$ norm.

\section{The symmetry space and the configuration of peaks}
\label{sec:symmetry}

\qquad Choose
\[
 0<\mu<-\limsup_{t\to0}\frac{g(t)}t,\qquad
 \Lambda>\max\left\{1,-\liminf_{t\to0}\frac{g(t)}t\right\}.
\]
By $(g_1)$ there exists $r_*>0$ such that
\begin{equation}\label{eq:small-slope}
 0<\mu\le-\frac{g(t)}{t}\le\Lambda\qquad (0<|t|\le r_*).
\end{equation}
Let $\varepsilon>0$ be a small parameter, to be fixed in Section~\ref{sec:variational}. For positive integers $k,m$, set
\[
\alpha=\frac{\pi}{k},\qquad
s=2\sin\alpha,\qquad
q=\cos\alpha.
\]
In what follows, we assume that all sufficiently large pairs $(k,m)$ satisfy the condition
\begin{equation}\label{eq:2.1}
1-3\varepsilon^2\le sm\le1-2\varepsilon^2.
\end{equation}
For each large $k$, the admissible interval for $m$ has length $\varepsilon^2/s\to\infty$ as $k\to\infty$. Since $k\asymp m$, we suppress $k$ in the notation. Here and below, fixing $m$ means fixing the pair $(k,m)$, and limits as $m\to\infty$ are taken along arbitrary sequences satisfying \eqref{eq:2.1}.

In $\mathbb R^3=\mathbb R^2\oplus\mathbb R e_3$, let
\[
 R_\theta=\begin{pmatrix}\cos\theta&-\sin\theta\\ \sin\theta&\cos\theta\end{pmatrix},
 \quad S=\operatorname{diag}(1,-1),
\]
\[
 R=\operatorname{diag}(R_{2\alpha},1),\quad
 \sigma_2=\operatorname{diag}(S,1),\quad
 \sigma_3=\operatorname{diag}(I_2,-1).
\]
It is easy to verify the relations $R^k=I$, $\sigma_2R\sigma_2=R^{-1}$,
$\sigma_3R=R\sigma_3$ and $\sigma_3\sigma_2=\sigma_2\sigma_3$, hence
\[
 \begin{aligned}
 \Gamma_k=\langle R,\sigma_2,\sigma_3\rangle
 &=\{\operatorname{diag}(R_{2\ell\alpha}S^j,\iota):
 0\le\ell<k,\ j=0,1,\ \iota=\pm1\}\\
 &\cong D_k\times\mathbb Z_2,\qquad |\Gamma_k|=4k .
 \end{aligned}
\]
In particular,
\begin{equation}\label{eq:2.2}
Oe_3=\iota e_3,\qquad \iota=\pm1,
\qquad\text{for every }O\in\Gamma_k.
\end{equation}

Let
\begin{equation}\label{eq:2.3}
\mathcal H=\{v\in H^1(\mathbb R^3):v(Ox)=v(x)\text{ a.e.\ for all }O\in\Gamma_k\}.
\end{equation}
Since $\nabla(v\circ O)=O^{\mathsf T}(\nabla v)\circ O$, each $O\in\Gamma_k$ acts isometrically on $H^1(\mathbb R^3)$ and $\mathcal H$ is a closed subspace.
Let $P$ be the averaging operator onto $\mathcal H$ given by
\begin{equation}\label{eq:2.4}
P:v\longmapsto\frac1{|\Gamma_k|}\sum_{O\in\Gamma_k}v(O\cdot).
\end{equation}
For $O_0\in\Gamma_k$, by reindexing the sum, we deduction that
\[
 \begin{aligned}
 (Pv)\circ O_0&=\frac1{4k}\sum_{O\in\Gamma_k}v\circ OO_0=Pv,\qquad
 Pv=v\quad(v\in\mathcal H),\\
 \langle Pv,\varphi\rangle_{H^1}
 &=\frac1{4k}\sum_{O\in\Gamma_k}\langle v,\varphi\circ O^{-1}\rangle_{H^1}
 =\langle v,P\varphi\rangle_{H^1}.
 \end{aligned}
\]
Consequently, $P$ is the orthogonal projection onto $\mathcal H$. Clearly, the embedding of $\mathcal H$ into $L^p(\mathbb R^3)$ is not compact for $2<p<6$.

Let $0\ne w\in C_c^\infty(\mathbb R^3)$ be radial and $e_3=(0,0,1)$.
Set $u_j=w(\cdot-je_3)$ and $v_j=w(\cdot+je_3)$, and
\begin{equation}\label{eq:2.5}
w_j=u_j+v_j=w(\cdot-je_3)+w(\cdot+je_3).
\end{equation}
Then, for $2<p<6$, there holds
\begin{equation}\label{eq:2.6}
w_j\in\mathcal H,\qquad
w_j\rightharpoonup0\text{ in }H^1(\mathbb R^3),\qquad
\|w_j\|_p^p\to2\|w\|_p^p.
\end{equation}

Indeed, by \eqref{eq:2.2} and radiality, we have that
\[
 w_j(Ox)=w(x-jO^{-1}e_3)+w(x+jO^{-1}e_3)=w_j(x).
\]
It is easy to verify that $\|w_j\|_{H^1}\le2\|w\|_{H^1}$ and $\langle w_j,\varphi\rangle_{H^1}=0$
for every $\varphi\in C_c^\infty(\mathbb R^3)$ provided that $j$ is sufficiently large.
Hence $w_j\rightharpoonup0$ in $H^1(\mathbb R^3)$. Moreover, for $p>1$, the mean value theorem gives
\begin{equation}\label{eq:scalar-inequality}
\bigl||a+b|^p-|a|^p-|b|^p\bigr|
\le (p2^{p-1}+1)\bigl(|a|^{p-1}|b|+|a||b|^{p-1}\bigr), \quad a,b\in\mathbb{R},\,\, p>1.
\end{equation}
If $\operatorname{supp}w\subset B_R$ and $j>R$, then $u_jv_j=0$, so the error in
\eqref{eq:scalar-inequality} vanishes pointwise and
$\|w_j\|_p^p=\|u_j\|_p^p+\|v_j\|_p^p=2\|w\|_p^p$.

We now localize the variational problem near the following configuration in the plane $\{x_3=0\}$. Let
$c_*=\frac1{4\Lambda}$ and $C_*=\frac4{\sqrt\mu}$. The closed rectangle $Q_m$ has coordinates
$x=(X,Y_1,\ldots,Y_m,\tau)$ satisfying
\begin{equation}\label{eq:2.7}
c_*\log m\le X\le C_*\log m,\qquad
c_*\log m\le Y_i\le2C_*\log m,\qquad
-\varepsilon\le\tau\le\varepsilon.
\end{equation}
Set
$\gamma=\sqrt{1-\tau^2},\qquad \delta=2\gamma-1-sm,$
and define
\begin{equation}\label{eq:2.8}
d=\frac{X+s\sum_{i=1}^mY_i}{\delta},\qquad
D=\gamma d,\qquad
t=\tau d,
\end{equation}
\[
sr_0=d+X,\qquad
b_i=d+Y_i,\qquad
r_j=r_0+\sum_{i=1}^jb_i,\qquad
\rho=qr_m+t.
\]
Since
$1-\gamma=\frac{\tau^2}{1+\gamma}$,
we have $\delta=2\gamma-1-sm=1-sm-\frac{2\tau^2}{1+\gamma}$ and $D^2+t^2=d^2$.
Moreover,
\begin{equation*}
sr_m=(d+X)+s\sum_{i=1}^m(d+Y_i)=d(1+sm)+X+s\sum_{i=1}^mY_i=d(1+sm+\delta)=2\gamma d=2D.
\end{equation*}
Once $\delta>0$ is established (see below), $x$ and $(r_0,\ldots,r_m,\rho)$ are smooth coordinates on neighborhoods of the respective closed sets. Indeed, the inverse is given by
\[
\begin{gathered}
D=\frac{sr_m}{2},\qquad t=\rho-qr_m,\qquad d=\sqrt{D^2+t^2},\qquad \tau=\frac{t}{d},\\
X=sr_0-d,\qquad Y_i=r_i-r_{i-1}-d .
\end{gathered}
\]
Here $D>0$, so that $\gamma=\frac{D}{d}$, and $X+s\sum_iY_i=sr_m-(1+sm)d=\delta d$.

For definiteness, we require
\begin{equation}\label{eq:2.9}
0<\varepsilon\le\frac1{100},\qquad
6\Bigl(\frac{C_*}{c_*}\Bigr)\varepsilon\le\frac1{100},
\qquad
\frac{0.02\sqrt\mu\,c_*}{3\varepsilon^2}>4+\Lambda C_*.
\end{equation}
Set $\gamma_0=\sqrt{1-\varepsilon^2}$. By \eqref{eq:2.1} and \eqref{eq:2.7},
\[
\frac{\varepsilon^2}{2}
\le\frac{2\gamma_0}{1+\gamma_0}\varepsilon^2
=2\varepsilon^2-\frac{2\varepsilon^2}{1+\gamma_0}
\le\delta=1-sm-\frac{2\tau^2}{1+\gamma}
\le3\varepsilon^2 .
\]
In view of $sm\le1$, we obtain
\[
c_*(1+sm)\log m\le X+s\sum_{i=1}^mY_i
\le C_*(1+2sm)\log m\le3C_*\log m .
\]
In particular,
\[
\begin{gathered}
\frac{c_*\log m}{3\varepsilon^2}\le d\le\frac{6C_*\log m}{\varepsilon^2},\\
\frac{\max\{X,Y_1,\ldots,Y_m\}}{d}
\le6\frac{C_*}{c_*}\varepsilon^2\le\frac1{100}.
\end{gathered}
\]
Since $s\le\frac{1-2\varepsilon^2}{m}$, we have $sd\le\frac{6C_*\log m}{m\varepsilon^2}\to0$.
Finally,
$e^{-0.02\sqrt\mu\,d} \le m^{-\frac{0.02\sqrt\mu\,c_*}{3\varepsilon^2}} \le m^{-4-\Lambda C_*}$,
where the last inequality follows from the third condition in \eqref{eq:2.9}. The lower bound $c_*/(3\varepsilon^2)$ for $d/\log m$
can be made arbitrarily large by further decreasing $\varepsilon$ before letting $m\to\infty$. This freedom will be used in the localization estimates.

Let
$e_\theta=(\cos\theta,\sin\theta,0)$ for an angle $\theta$
and define the centers
\begin{equation}\label{eq:2.10}
P_{j,\ell}=r_je_{2\ell\alpha}\quad(+),\qquad
Q_\ell^-=\rho e_{(2\ell+1)\alpha}\quad(-),
\end{equation}
where $0\le j\le m$ and $0\le\ell<k$. There are $M=k(m+2)$ centers in $m+2$ orbits of size $k$ under $\Gamma_k$. At each center, the stabilizer contains the reflection in the horizontal plane and the reflection in the vertical plane through that center and the $x_3$-axis; hence its fixed vectors form the horizontal radial line through the center. Put $a_j=sr_j$ for $j=0,\ldots,m$.

\begin{lemma}\label{lem:voronoi-disks}
Let $\{a_i\}$ be a finite family of points in $\mathbb R^3$ at mutual distances at least $d>0$, and write $V_i=\{y:|y-a_i|\le |y-a_j|\text{ for all }j\}$. Suppose $|a_j-a_i|=\ell\le1.05d$ for $i\ne j$. Let $D_{ij}$ be the disk of radius $d/8$ centered at the midpoint of $[a_i,a_j]$ in its perpendicular bisecting plane. Then $D_{ij}\subset\partial V_i\cap\partial V_j$. On $D_{ij}$, the distance to either $a_i$ or $a_j$ is at most $0.54d$, while the distance to every other center exceeds $0.72d$. On the part of any cell boundary outside the disks $D_{ij}$ with $\ell\le1.05d$, the distance to the nearest center is at least $0.51d$.
\end{lemma}

\begin{proof}
Set $p=(a_i+a_j)/2$. By orthogonality, every $y\in D_{ij}$ satisfies
\[
|y-a_i|=|y-a_j|=\sqrt{\ell^2/4+|y-p|^2}
\le d\sqrt{0.525^2+1/64}<0.54d .
\]
If $a_s$ is a third center, then the parallelogram identity and $|a_s-a_i|,|a_s-a_j|\ge d$ give
\[
|a_s-p|^2=\tfrac12\bigl(|a_s-a_i|^2+|a_s-a_j|^2\bigr)-\tfrac{\ell^2}{4}
\ge d^2(1-0.525^2)>(0.85d)^2.
\]
Hence
$|y-a_s|\ge|a_s-p|-|y-p|>0.85d-\frac d8>0.72d>|y-a_i|,$
which shows that $D_{ij}\subset\partial V_i\cap\partial V_j$ and yields the stated distance bounds.

Conversely, any point of a cell boundary belongs to $\partial V_i\cap\partial V_j$ for some $i\ne j$. If $\ell=|a_i-a_j|>1.05d$, then $|y-a_i|\ge\ell/2>0.525d$. Otherwise, outside $D_{ij}$ we have $|y-p|\ge d/8$, whence
\[
|y-a_i|=|y-a_j|\ge \sqrt{d^2/4+d^2/64}>0.51d .
\]
\end{proof}

\begin{lemma}\label{lem:separation}
The minimal distance between the centers in \eqref{eq:2.10} is $d$. The pairs at distance at most $1.05d$ are precisely the consecutive spoke pairs of lengths $b_i$, the adjacent angular pairs on positive rings with $a_j=sr_j\le1.05d$, and the pairs joining a negative center to either incident outer vertex, which have length $d$. In particular, the angular pairs on ring zero are included. Hence the corresponding disks $D_{ij}$ and the complement estimate satisfy the hypotheses of Lemma~\ref{lem:voronoi-disks}.
\end{lemma}

\begin{proof}
We measure angular separations in $[0,\pi]$. Positive rays differ by multiples of $2\alpha$, as do negative rays, while positive and negative rays differ by odd multiples of $\alpha$. For all sufficiently large $m$, uniformly on $Q_m$,
\[
\begin{gathered}
s\asymp m^{-1},\qquad d\le sr_0=d+X\le1.01d,\\
s\rho=(2q\gamma+s\tau)d\ge(2q\sqrt{1-\varepsilon^2}-s\varepsilon)d\ge1.99d.
\end{gathered}
\]
Here $q\to1$ and $s\to0$ for fixed $\varepsilon$.

\emph{Positive centers on the same ray.} Consecutive centers are separated by $d\le b_i\le1.01d$, while all other such distances are at least $2d$.

\emph{Positive centers on adjacent rays ($\theta=2\alpha$).} For radii $r_j$ and $r_{j'}$, the squared distance is
\[
(r_{j'}-r_j)^2+4r_jr_{j'}\sin^2\alpha=(r_{j'}-r_j)^2+s^2r_jr_{j'}.
\]
If $j'=j$, this equals $a_j^2=(sr_j)^2$. The adjacent angular pairs on ring $j$ are retained exactly when $a_j\le1.05d$. If $j'\ne j$, then $|r_{j'}-r_j|\ge d$ and $r_j,r_{j'}\ge r_0$, so the squared distance is at least $d^2+s^2r_0^2\ge2d^2$. For an angular separation of at least $4\alpha$, the distance is at least $2r_0\sin(2\alpha)=2qsr_0\ge1.9d$ for sufficiently large $m$.

\emph{Negative centers on distinct rays.} The distance is at least $2\rho\sin\alpha=s\rho\ge1.99d$.

\emph{Mixed pairs at angle $\alpha$.} Put $z=r_m-r_j\ge0$. Since $Q_0^-=\rho e_\alpha$, $P_{j,0}=r_je_0$ and $\rho=qr_m+t$,
\[
|P_{j,0}-Q_0^-|^2
=r_j^2+\rho^2-2r_j\rho q
=|P_{m,0}-Q_0^-|^2+z^2+2z(qt-r_m(1-q^2)).
\]
Now $|P_{m,0}-Q_0^-|^2=(r_m-\rho q)^2+\rho^2s^2/4=d^2$ (see the computation below), and
$r_m(1-q^2)=r_m\sin^2\alpha=\frac{sD}{2}$, since $sr_m=2D$. Hence
\[
|P_{j,0}-Q_0^-|^2=d^2+z^2+2z\Bigl(qt-\frac{sD}{2}\Bigr).
\]
For $j=m$, this equals $d^2$. For $j<m$ we have $z\ge d$ and $|qt-sD/2|\le(\varepsilon+s/2)d$. Since $s\le\varepsilon$ for sufficiently large $m$,
\[
|P_{j,0}-Q_0^-|^2\ge d^2+(1-2\varepsilon-s)z^2\ge1.97d^2>(1.05d)^2 .
\]
Thus the only mixed pairs at angle $\alpha$ within distance $1.05d$ are those incident to the outer vertices, of length exactly $d$.

\emph{Mixed pairs at folded angles $\theta\ge3\alpha$.} By the cosine rule,
\[
|P_{j,\ell}-Q_{\ell'}^-|^2\ge4r_j\rho\sin^2\frac\theta2
\ge4r_0\rho\sin^2\frac{3\alpha}{2},
\]
so the distance is at least $2\sqrt{r_0\rho}\sin(3\alpha/2)$. Since
$s\sqrt{r_0\rho}=\sqrt{(sr_0)(s\rho)}\ge\sqrt{1.99}\,d$
and $2\sin(3\alpha/2)/s\to3/2$, this lower bound exceeds $2d$ for all sufficiently large $m$.

Finally, suppressing the vanishing third coordinate, a direct computation for $j=m$ and $\ell=0$, with $e_0=(1,0)$, $e_\alpha=(q,\sin\alpha)$ and $r_m=2D/s$, gives
\[
\rho e_\alpha-r_me_0
=d\bigl(\tau q-\tfrac{\gamma s}{2},\ \gamma q+\tfrac{\tau s}{2}\bigr)
=d\bigl(\tau e_\alpha+\gamma e_{\alpha+\pi/2}\bigr),
\]
whose squared length is $d^2(\tau^2+\gamma^2)=d^2$. This confirms $|P_{m,0}-Q_0^-|=d$ and the identity used in Appendix~\ref{app:B}. Hence all separations are at least $d$.
\end{proof}

\section{The variational setting and compactness}
\label{sec:variational}

\subsection{Truncation of the nonlinearity}
\label{sec:truncation}

\qquad Denote the original nonlinearity by $g_{\rm orig}$ and its primitive by $G_{\rm orig}$. We may choose $\zeta$ in $(g_3)$ so that $g_{\rm orig}(\zeta)>0$. Indeed, start with $b>0$ such that $G_{\rm orig}(b)>0$. Between the last zero of $G_{\rm orig}$ on $[0,b]$ and $b$, the primitive is positive; hence, by the mean value theorem, there exists such a $\zeta$ in this interval. Set
\[
 s_0=\inf\{s>\zeta:g_{\rm orig}(s)=0\},\qquad \inf\varnothing=\infty .
\]
Then $s_0>\zeta$ and $g_{\rm orig}>0$ on $[\zeta,s_0)$. Define
\begin{equation}\label{eq:BL-trunc}
 g(s)=
 \begin{cases}
 g_{\rm orig}(s),& |s|\le s_0,\\
 0,& |s|>s_0 ,
 \end{cases}
 \qquad G(s)=\int_0^s g(t)\,dt.
\end{equation}
The modified nonlinearity $g$ is continuous and odd, with $G(\zeta)>0$. If $s_0<\infty$, then continuity gives $g_{\rm orig}(s_0)=0$. If $s_0=\infty$, then positivity on $[\zeta,\infty)$ and $(g_2)$ give $g(s)/s^5\to0$ as $s\to+\infty$. Thus, in both cases, for every $\epsilon>0$, we deduce that
\begin{equation}\label{eq:3.1}
 \mu\le-\frac{g(t)}t\le\Lambda\quad(0<|t|\le r_*),
 \qquad |g(t)|\le C_\epsilon |t|+\epsilon |t|^5\quad(t\in\mathbb R).
\end{equation}
Here the slope interval is unchanged, since $G_{\rm orig}<0$ on $(0,r_*]$. Put $\nu=\mu/2$. The slope bounds and the growth at infinity give
\begin{equation}\label{eq:3.1-1}
 tg(t)\le-\nu t^2+C|t|^6,\qquad
 G(t)\le-\frac{\nu}{2}t^2+C|t|^6,\qquad
 |G(t)|\le C(t^2+|t|^6).
\end{equation}
To prove the first inequality, we bound $(tg(t)+\nu t^2)/|t|^6$ from above on $|t|\ge r_*$ and use the slope bound elsewhere. The second inequality follows by integration and the evenness of $G$.

Suppose that $s_0<\infty$ and that $U\in H^1(\mathbb R^3)$ solves $-\Delta U=g(U)$. Testing with $(U-s_0)^+$ gives
\[
 \int_{\{U>s_0\}}|\nabla U|^2=\int_{\{U>s_0\}}g(U)(U-s_0)=0.
\]
Since $(U-s_0)^+\in H^1(\mathbb R^3)$, we deduce that $(U-s_0)^+=0$. Applying the same argument to $-U$ yields $|U|\le s_0$. Thus every solution of the modified equation solves \eqref{eq:1.1} with $g_{\rm orig}$, and $G_{\rm orig}(U)=G(U)\in L^1(\mathbb R^3)$. The latter conclusion is immediate also when $s_0=\infty$. Henceforth $J$ denotes the functional \eqref{eq:1.2} associated with the modified primitive, until we return to the original equation. Uniform constants may depend on the nonlinearity and on the fixed auxiliary choices.

\subsection{Ground states}
\label{sec:groundstates}

\qquad For $v\in H^1(\mathbb R^3)$, we define
\begin{equation}\label{eq:pohozaev}
\mathcal{P}(v)=\left.\frac{d}{dt}J(v(\cdot/t))\right|_{t=1}
=\frac12\|\nabla v\|_2^2-3\int_{\mathbb R^3}G(v)\,dx.
\end{equation}
By standard argument, $J\in C^1(H^1(\mathbb R^3),\mathbb R)$ and
\[
 J'(v)\varphi=\int_{\mathbb R^3}\big(\nabla v\cdot\nabla\varphi-g(v)\varphi\big)\,dx, \quad \varphi\in H^1(\mathbb{R}^3).
\]
Set
\[
 A(v)=\tfrac12\|\nabla v\|_2^2,\qquad B(v)=\int_{\mathbb R^3}G(v)\,dx .
\]
For $B(v)>0$ and $v_\rho(x)=v(x/\rho)$, we claim that
\begin{equation}\label{eq:3.2}
J_{\max}(v)
:=\max_{\rho>0}J(v(\cdot/\rho))
=\frac{1}{3\sqrt6}\,
\frac{\|\nabla v\|_2^3}{\sqrt{\int_{\mathbb R^3}G(v)\,dx}}.
\end{equation}
The maximum is attained precisely at those $\rho>0$ for which $\mathcal{P}(v(\cdot/\rho))=0$. Hence
\begin{equation}\label{eq:ground-level}
c:=\inf_{\int_{\mathbb{R}^3} G(v)\, dx>0}J_{\max}(v)
=\inf_{\substack{v\ne0\\ \mathcal{P}(v)=0}}J(v).
\end{equation}
Indeed, $A(v_\rho)=\rho A(v)$ and $B(v_\rho)=\rho^3 B(v)$. Set
$\phi(\rho)=J(v_\rho)=\rho A(v)-\rho^3 B(v)$, we obtain
\begin{equation}\label{eq:3.2-1}
 \phi'(\rho)=A(v)-3\rho^2B(v),\qquad
 \mathcal P(v_\rho)=\rho A(v)-3\rho^3B(v)=\rho\phi'(\rho).
\end{equation}
Thus $\phi$ has its unique maximum at $\rho_*=\sqrt{A(v)/(3B(v))}$ and
\[
 \mathcal P(v_{\rho_*})=0,\qquad
 \phi(\rho_*)=\tfrac23\rho_* A(v)=\frac{2A(v)^{3/2}}{3\sqrt{3B(v)}}
 =\frac{\|\nabla v\|_2^3}{3\sqrt{6B(v)}} .
\]
Conversely, $\mathcal P(w)=0$ and $w\ne0$ imply $A(w)=3B(w)>0$ and
\[
 J_{\max}(w)=J(w)=\tfrac23 A(w)=\tfrac13\|\nabla w\|_2^2.
\]
This proves \eqref{eq:3.2} and \eqref{eq:ground-level}. In what follows, minimization over $\{v:\mathcal P(v)=0\}$ always excludes the zero function.

\begin{lemma}\label{lem:uniform-regularity}
Let $A,B>0$ and suppose that $v\in H^1(B_2)$ is a weak solution of
\[
 -\Delta v=c(x)g(v)+h(x),\qquad
 \|c\|_\infty+\|h\|_\infty\le A,\qquad \|v\|_{H^1(B_2)}\le B .
\]
Then $v\in W^{2,p}_{\rm loc}(B_2)$ for every $1<p<\infty$ and
\[
 \|v\|_{C^{1,1/6}(\overline B_1)}+\|v\|_{W^{2,18/5}(B_1)}\le C_{A,B}.
\]
If $h(x)=0$ in $B_2$, the right-hand side can be replaced by $C_{A,B}\|v\|_{H^1(B_2)}$. In particular, for a global $H^1(\mathbb R^3)$ solution with bounded $c(x)$ and bounded, compactly supported $h(x)$, there holds $v(\cdot+a)\to0$ in $C^1_{\rm loc}(\mathbb R^3)$ as $|a|\to\infty$.
\end{lemma}

\begin{proof}
Let $u=|v|+\|h\|_\infty$ and $\phi_\delta(t)=(t^2+\delta^2)^{1/2}$.
For $0\le\varphi\in C_c^\infty(B_2)$, by testing with $\phi_\delta'(v)\varphi$, we have that
\[
 \begin{aligned}
 \int_{B_2}\nabla\phi_\delta(v)\cdot\nabla\varphi\, dx
 &=\int_{B_2}(c(x)g(v)+h)\phi_\delta'(v)\varphi\, dx
   -\int_{B_2}\phi_\delta''(v)|\nabla v|^2\varphi\, dx\\
 &\le \int_{B_2}|c(x)g(v)+h|\varphi\,dx.
 \end{aligned}
\]
Since $\phi_\delta(v)\to|v|$ in $H^1(B_2)$ by dominated convergence theorem, \eqref{eq:3.1}
with parameter $\epsilon/A$ yields, in the sense of distributions, that
\begin{equation}\label{eq:3.3-1}
 -\Delta u\le |c(x)g(v)+h|
 \le D_{A,\epsilon}u+\epsilon u^5,\qquad D_{A,\epsilon}=AC_{\epsilon/A}+1.
\end{equation}
Let $u_T=\min(u,T)$, $z=uu_T^2$ and let $0\le\eta\in C_c^\infty(B_2)$ be equal to one on $B_{3/2}$.
Since
\[
 \nabla u\cdot\nabla(uu_T^4)=
 \begin{cases}
 (5/9)|\nabla z|^2,&u\le T,\\
 |\nabla z|^2,&u>T,
 \end{cases}\qquad
 uu_T^4|\nabla u|\le z|\nabla z|,
\]
by multiplying \eqref{eq:3.3-1} by $\eta^2uu_T^4$, we have
\[
 \begin{aligned}
 \tfrac59\int \eta^2|\nabla z|^2
 &\le 2\int_{\mathbb{R}^3}\eta z|\nabla z||\nabla\eta|
     \, dx+\int_{\mathbb{R}^3}(D_{A,\epsilon}+\epsilon u^4)(\eta z)^2\, dx,\\
 \|\eta z\|_6^2
 &\le C_{\eta,A,\epsilon}\int_{B_2}u^6
      +C\epsilon\|u\|_{L^6(B_2)}^4\|\eta z\|_6^2,
 \end{aligned}
\]
where we have used Young's and Sobolev's inequalities together with $z^2\le u^6$.
Since $\|u\|_{L^6(B_2)}\le C(A+B)$, we choose $\epsilon$ so that the last coefficient is at most $1/2$.
Letting $T\to\infty$, we obtain
\begin{equation}\label{eq:3.3-2}
 \|v\|_{L^{18}(B_{3/2})}\le C_{A,B}D,\qquad
 D=\|v\|_{H^1(B_2)}+\|h\|_\infty .
\end{equation}
Since $D\le A+B$, taking the norms on the right-hand side over $B_{3/2}$ gives
\[
 \begin{aligned}
 \|c(x)g(v)+h\|_{L^{18/5}(B_{3/2})}
 &\le C_A\big(|B_{3/2}|^{1/9}\|v\|_6+\|v\|_{18}^5\big)
       +|B_{3/2}|^{5/18}\|h\|_\infty\\
 &\le C_{A,B}(D+D^5)\le C_{A,B}'D .
 \end{aligned}
\]
By interior estimates and Morrey's inequality, we get
\[
 \|v\|_{C^{1,1/6}(\overline B_1)}+\|v\|_{W^{2,18/5}(B_1)}
 \le C\|v\|_{W^{2,18/5}(B_{4/3})}\le C_{A,B}D .
\]
Repeating the cutoff argument on concentric balls compactly contained in $B_2$, we obtain local boundedness.
Thus $c(x)g(v)+h\in L^\infty_{\rm loc}(B_2)$, which yields $v\in W^{2,p}_{\rm loc}(B_2)$ for every $1<p<\infty$.

For a global solution $v\in H^1(\mathbb R^3)$, we infer that
\begin{equation}\label{eq:3.3-3}
 \sup_{|a|\ge R}\|v\|_{H^1(B_2(a))}^2
 \le\int_{|x|\ge R-2}(|v|^2+|\nabla v|^2)\,dx\longrightarrow0 .
\end{equation}
For large $|a|$, $h=0$ in $B_2(a)$; hence
$\|v(\cdot+a)\|_{C^{1,1/6}(\overline B_1)}
 \le C_{A,1}\|v\|_{H^1(B_2(a))}\to0$.
A finite covering then yields the assertion on every compact set.
\end{proof}

\begin{lemma}\label{lem:groundstates}
$(i)$ $0<c<\infty$. \\
$(ii)$ The set $\mathcal K$ of positive radial minimizers centered at the origin on $\mathcal{P}(v)=0$ is nonempty and compact in $H^1(\mathbb R^3)$ and in $C^1_{\mathrm{loc}}(\mathbb R^3)$. Moreover, every minimizer at level $c$ on $\mathcal P(v)=0$ has the form $\pm w(\cdot-a)$ for some $w\in\mathcal K$ and $a\in\mathbb R^3$. Furthermore, for $w\in\mathcal K$,
\[
J'(w)=0,\qquad
\|\nabla w\|_2^2=3c,\qquad
\int_{\mathbb R^3}G(w)\,dx=\frac c2.
\]
The functions $w$ are nonincreasing in $r=|x|$, and $w$ and $w'$ decay exponentially, uniformly with respect to $w\in\mathcal K$. For sufficiently large $r$, put $W(r)=rw(r)$; then
\begin{equation}\label{eq:3.3}
 -\sqrt\Lambda\le\frac{W'}{W}\le-\sqrt\mu,
 \qquad
 \sqrt\mu+\frac1r\le-\frac{w'}w\le\sqrt\Lambda+\frac1r .
\end{equation}
\end{lemma}

\begin{proof}
\textbf{Step 1. Existence and compactness.}
Take a smooth function $0\le v_R\le\zeta$ equal to $\zeta$ on $B_R$ and vanishing outside $B_{R+1}$. A direct calculation gives
\[
 B(v_R)=|B_R|G(\zeta)+O(R^2)>0\quad(R\ \text{large}),
 \qquad c\le J_{\max}(v_R)<\infty.
\]
If $v\ne0$ and $\mathcal P(v)=0$, then \eqref{eq:3.1-1} gives
\begin{equation*}
\|\nabla v\|_2^2+3\nu\|v\|_2^2 \le C\|v\|_6^6\le C'\|\nabla v\|_2^6,\quad J(v)=\frac13\|\nabla v\|_2^2.
\end{equation*}
In particular, $c>0$. For $B(v)>0$, by equimeasurability, the evenness of $G$ and the P\'olya--Szeg\H{o} inequality, there holds
\[
 B(|v|^*)=B(v),\qquad
 \|\nabla |v|^*\|_2\le\|\nabla v\|_2,\qquad
 J_{\max}(|v|^*)\le J_{\max}(v).
\]
Rearranging and then dilating yields a nonnegative radial minimizing sequence on $\mathcal P(v)=0$.

We now prove the following claim for arbitrary sequences in $H^1(\mathbb R^3)$:
\[
\|\nabla v_n\|_2^2\to3c,\qquad
\int_{\mathbb{R}^3} G(v_n)\, dx\to\frac c2,\qquad
v_n\rightharpoonup v\ne0
\quad\Longrightarrow\quad
v_n\to v\text{ in }H^1(\mathbb{R}^3).
\]
Put $z_n=v_n-v$. Passing to a subsequence, $z_n\to0$ almost everywhere. By \eqref{eq:3.1} and Young's inequality, we deduce that
\[
 |G(a+b)-G(b)-G(a)|
 \le\epsilon(|b|^2+|b|^6)+C_\epsilon(|a|^2+|a|^6).
\]
Taking $a=v$ and $b=z_n$, it is easy to verify that (letting $\epsilon\downarrow0$)
\[
 \begin{aligned}
 B(v_n)&=B(v)+B(z_n)+o(1),\\
 \|\nabla v_n\|_2^2&=\|\nabla v\|_2^2+\|\nabla z_n\|_2^2+o(1).
 \end{aligned}
\]
By \eqref{eq:3.2}, $J_{\max}(u)\ge c$ whenever $B(u)>0$; hence, for every $u\in H^1(\mathbb R^3)$, there holds
\begin{equation}\label{eq:ground-inequality}
\int_{\mathbb R^3}G(u)\,dx
\le\frac{\|\nabla u\|_2^6}{54c^2}.
\end{equation}
Consequently, with $t=\|\nabla v\|_2^2/(3c)\in(0,1]$,
\[
 \tfrac c2\le\frac{\|\nabla v\|_2^6+\|\nabla z_n\|_2^6}{54c^2}+o(1)
 \quad\Longrightarrow\quad
 1\le t^3+(1-t)^3=1-3t(1-t).
\]
Thus $t=1$ and $\|\nabla z_n\|_2\to0$. Applying \eqref{eq:ground-inequality} separately to $v$ and $z_n$ gives
\[
 0\le\tfrac c2-B(v)=\lim_n B(z_n)\le0,\qquad
 \tfrac\nu2\|z_n\|_2^2\le C\|z_n\|_6^6-B(z_n)\to0 .
\]
Since this argument applies to every subsequence, the claim follows.

Every radial minimizing sequence $(v_n)$ on $\mathcal P(v)=0$ is bounded in $H^1(\mathbb R^3)$
and satisfies $\|\nabla v_n\|_2^2\to3c$ and $B(v_n)\to c/2$.
If a subsequence converged weakly to zero, then radial compactness \cite{Lions,Strauss}
would give $\|v_n\|_4\to0$ along that subsequence. Since $G\le0$ near zero and $G(t)=o(|t|^6)$ at infinity, we deduce that
\[
 0<\tfrac c2=\lim_n B(v_n)
 \le\limsup_n\big(\epsilon\|v_n\|_6^6+C_\epsilon\|v_n\|_4^4\big)\le C\epsilon
\]
for every $\epsilon>0$, a contradiction. This proves attainment and compactness in the radial class.

\textbf{Step 2. Regularity and sign.}
A minimizer $v$ on $\mathcal P(v)=0$ minimizes $J_{\max}$ on the open set $\{B>0\}$.
By $\rho_*=\sqrt{A/(3B)}$, we have $\rho_*(v)=1$, whence
\[
 0=J_{\max}'(v)=A'(v)-B'(v)+\big[A(v)-3B(v)\big]\rho_*'(v)=J'(v).
\]
By Lemma~\ref{lem:uniform-regularity}, $v\in C^1(\mathbb R^3)\cap W^{2,p}_{\rm loc}(\mathbb R^3)$ for $1<p<\infty$.
Since $G$ is even and $\|\nabla |v|\|_2=\|\nabla v\|_2$, $|v|$ also minimizes $J$ on $\mathcal P(v)=0$ and solves
\[
 -\Delta |v|=a(x)|v|,\qquad
 a(x)=\begin{cases}g(|v|)/|v|,&v\ne0,\\0,&v=0.\end{cases}
\]
By \eqref{eq:3.1}, $a\in L^\infty_{\rm loc}$, and Harnack's inequality gives $|v|>0$. Hence $v$ has constant sign.

\textbf{Step 3. Symmetry and decay.}
By \eqref{eq:3.2} and Step~1, we see that
\[
\min\left\{\|\nabla v\|_2^2:
v\in H^1(\mathbb R^3),\ \int_{\mathbb{R}^3} G(v)\, dx=\frac c2\right\}=3c.
\]
The minimizers here are precisely those on the Pohozaev constraint, since
\[
 B(v)=c/2,\quad \|\nabla v\|_2^2=3c
 \quad\Longleftrightarrow\quad \mathcal P(v)=0,\quad J(v)=c.
\]
The constraint value $c/2$ is nonzero. Moreover, the even reflection of either half of an $H^1$ function across any affine plane belongs to $H^1(\mathbb R^3)$, since the two traces agree.
Every minimizer is of class $C^1$ by Step~2. Therefore the single-constraint symmetry theorem of Mari\c{s} \cite{Mari} yields radial symmetry about some point.
After a translation and, if necessary, a change of sign, the minimizer belongs to $\mathcal K$.

For a positive radial minimizer $w$ we have $(r^2w')'=-r^2g(w)$, hence
\begin{equation*}
w'(r)=-\frac1{r^2}\int_0^rt^2g(w(t))\,dt=O(r),\quad r\rightarrow0+.
\end{equation*}
Moreover,
\begin{equation*}
\frac d{dr}\left(\frac12w'(r)^2+G(w(r))\right)
=w'\bigl(w''+g(w)\bigr)=-\frac2r w'(r)^2.
\end{equation*}
By Lemma~\ref{lem:uniform-regularity}, $w(r)\to0$ as $r\to+\infty$. Suppose that $w$ increases somewhere. Choose $r>0$ with $w(r)>\min_{[0,r]}w$ and a point $s\in[0,r)$ at which this minimum is attained. Then $w'(s)=0$, also in the case $s=0$. Since $w>0$ and $w$ decays, there exists $r_0>r$ such that $w(r_0)=w(s)$. The function $F(r)=\frac12w'(r)^2+G(w(r))$ is continuous at zero and satisfies $F(r_0)<F(s)$, since $w'$ is nonzero on a subinterval of $[s,r_0]$. Hence
$\frac12w'(r_0)^2+G(w(s))=F(r_0)<F(s)=G(w(s)),$
a contradiction. Thus $w$ is nonincreasing. We shall need strict decrease only in the tail, which is established below.

Step~1 yields compactness of $\mathcal K$ in $H^1(\mathbb R^3)$, and the uniform local $C^{1,1/6}$ bounds of Lemma~\ref{lem:uniform-regularity} then give compactness in $C^1_{\rm loc}(\mathbb R^3)$. Since
$|B_r|w(r)^2\le\|w\|_2^2,$
we have $w(r)\le Cr^{-3/2}$ for all sufficiently large $r$, uniformly on $\mathcal K$. For such $r$, put $y(r)=rw(r)$. Since $w$ solves the radial equation $w''+\frac2rw'+g(w)=0$,
we have $y''=2w'+rw''=-rg(w)$,
so by \eqref{eq:3.1}
$\mu y\le y''=-rg(w)\le\Lambda y$,
and $\int_0^\infty y^2\,dr=\|w\|_2^2/(4\pi)$. The preceding decay bound gives $y\to0$. By convexity, $y'\le0$ and $y'\to0$. For $a>0$,
\[
 (e^{-ar}(y'+ay))'=e^{-ar}(y''-a^2y).
\]
The derivative is nonnegative for $a=\sqrt\mu$ and nonpositive for $a=\sqrt\Lambda$, while in both cases the expression being differentiated tends to zero. Hence
$-\sqrt\Lambda\le y'/y\le-\sqrt\mu$,
and integration gives, for $s\ge r\ge R$,
$y(r)e^{-\sqrt\Lambda(s-r)}\le y(s)\le y(r)e^{-\sqrt\mu(s-r)}.$
Since
$-\frac{w'}w=\frac1r-\frac{y'}y$,
we obtain \eqref{eq:3.3} and, after increasing $R$, the uniform exponential decay of $w$ and $w'$ (the latter follows from $|w'|\le Cw$ on $[R,\infty)$ combined with the interior estimates on compact sets).
\end{proof}

\begin{lemma}\label{lem:pro}
Choose $R$ so large that \eqref{eq:3.3} holds for every $r\ge R/2$ and every $w\in\mathcal K$. Let $h$ be a smooth radial function which is positive in $B_R$, vanishes outside $B_R$ and satisfies $h'(r)<0$ for $0<r<R$. Denote $h_j=\partial_jh$, we have
\begin{equation}\label{eq:3.4}
\int_{\mathbb R^3}h_j\partial_lw\,dx
=\beta(w)\delta_{jl},
\qquad
\beta(w)=\frac{4\pi}{3}\int_0^\infty r^2h'(r)w'(r)\,dr,
\end{equation}
and
\[
\inf_{w\in\mathcal K}\beta(w)>0.
\]
\end{lemma}
\begin{proof}
In polar coordinates $x=r\omega$, $\partial_j h=h'(r)\omega_j$ and $\partial_l w=w'(r)\omega_l$. Hence
\begin{equation}\label{eq:3.4-1}
 \int_{\mathbb R^3}h_j\partial_l w\,dx
 =\int_0^\infty r^2 h'(r)w'(r)\,dr\int_{\mathbb S^2}\omega_j\omega_l\,d\sigma .
\end{equation}
By reflection and permutation of the coordinates, it is easy to check that
\[
 \int_{\mathbb S^2}\omega_j\omega_l\,d\sigma
 =\frac{\delta_{jl}}3\int_{\mathbb S^2}|\omega|^2\,d\sigma
 =\frac{4\pi}3\delta_{jl}.
\]
By monotonicity, the compactness of $\mathcal K$ and \eqref{eq:3.3}, we conclude that
\[
 \beta(w)\ge\frac{4\pi\sqrt\mu}3
 \left(\min_{\widetilde w\in\mathcal K}\widetilde w(R)\right)
 \int_{R/2}^R r^2(-h'(r))\,dr>0 .
 \qedhere
\]
\end{proof}

\begin{remark}
Put $\beta_0=\inf_{w\in\mathcal K}\beta(w)>0$. Then the matrix in \eqref{eq:3.4}
has an inverse of norm at most $\beta_0^{-1}$. In particular, the three moments detect translations uniformly on $\mathcal K$.
\end{remark}

\begin{lemma}\label{lem:center}
Suppose that $(v_n)\subset H^1(\mathbb R^3)$ satisfies
\[
\|\nabla v_n\|_2^2\to3c,\qquad
\int_{\mathbb{R}^3} G(v_n)\, dx\to\frac c2,\qquad
\liminf_{n\to\infty}\int_{\mathbb{R}^3} v_n h\,dx>0,
\]
and
$\int_{\mathbb{R}^3} v_n\nabla h\,dx\to0$, where $h$ is given in Lemma~\ref{lem:pro}. Then $\operatorname{dist}_{H^1}(v_n,\mathcal K)\to0$.
\end{lemma}

\begin{proof}
By \eqref{eq:3.1-1} and the Sobolev's inequality, we have that
\[
 \tfrac\nu2\|v_n\|_2^2\le C\|v_n\|_6^6-B(v_n)\le C .
\]
Every subsequence admits a further subsequence such that $v_n\rightharpoonup v$ in $H^1(\mathbb{R}^3)$ and
$\int_{\mathbb R^3}vh\,dx=\lim_n\int_{\mathbb R^3}v_nh\,dx>0$. It follows from Step~1 of Lemma~\ref{lem:groundstates} that we conclude the strong convergence. Thus
$\mathcal P(v)=0$, $J(v)=c$ and the sign condition implies $v=w(\cdot-a)$ for some $w\in\mathcal K$.
If $a\ne0$, put $e=a/|a|$. Since $\int_{\mathbb R^3} v_n\nabla h\, dx\to0$ and $w$ is radial, then
\[
0=e\cdot\int_{\mathbb{R}^3} v\nabla h\,dx
=\int_{x\cdot e>0}
 \frac{x\cdot e}{|x|}h'(|x|)\bigl(w(|x-a|)-w(|x+a|)\bigr)\,dx<0.
\]
Indeed, $|x-a|<|x+a|$ when $x\cdot e>0$, and $|x+a|>|x|>R/2$ on the part of this half-space with $R/2<|x|<R$.
There $h'<0$ and \eqref{eq:3.3} gives strict decrease of $w$ beyond $R/2$.
Hence $a=0$, and the subsequence criterion yields the claim.
\end{proof}

\subsection{The penalized functional}
\label{sec:penalty}

\qquad First we record how translations and dilations act on a single profile. For
$w\in\mathcal K$ put $w_{a,\lambda}(y)=w(\lambda(y-a))$ with $\lambda>0$, and let
$\Phi(v)=\int_{\mathbb R^3}\nabla h\,v\,dy$.
From radial symmetry and \eqref{eq:3.4}, we deduce that
\[
 \begin{aligned}
 \Phi(w_{0,\lambda})&=0,\qquad
 \left.\partial_{a_l}\Phi_j(w_{a,1})\right|_{a=0}
 =-\int_{\mathbb R^3}h_j\partial_lw\,dy=-\beta(w)\delta_{jl},\\
 \mathcal P(w_{a,\lambda})
 &=\frac{3c}{2}\left(\lambda^{-1}-\lambda^{-3}\right)
 =3c(\lambda-1)+O((\lambda-1)^2).
 \end{aligned}
\]
Hence, at $(0,1)$, there hold
\[
 D_{(a,\lambda)}(\mathcal P,\Phi)
 =\begin{pmatrix}0_{1\times3}&3c\\-\beta(w)I_3&0_{3\times1}\end{pmatrix},
 \qquad \det D_{(a,\lambda)}(\mathcal P,\Phi)
 =3c\beta(w)^3\ge3c\beta_0^3>0 .
\]
In the multipeak problem, we use the potential integral to control the scale of the reference profile, since
\[
 \int_{\mathbb R^3}G(w_{a,\lambda})\,dy=\frac c{2\lambda^3}.
\]

Let $\mathcal C_m$ be the set of centers in \eqref{eq:2.10}, let $n=m+2$ and note that
$\#\mathcal C_m=M=kn$. Each center $a=a(x)$ has sign $\sigma_a$ and orbit index
$i(a)\in\{1,\ldots,n\}$. In what follows, sums over $a$ are always taken over $\mathcal C_m$.
We choose a common positive exponent $b$ for the cutoff estimates below, independent of $L_0$, $\varepsilon$ and $m$.
It suffices to take $b\le\min\{\sqrt\mu/20,\kappa/5\}$ after fixing the small constant $\kappa$ in Section~\ref{sec:localization}.
Choose $L_0$ such that $bL_0>2$ and put $L=L_0\log m$. Next, fix $\varepsilon$ satisfying \eqref{eq:2.9} and $c_*/(3\varepsilon^2)\ge5L_0$. Then
\begin{equation}\label{eq:4L-d}
 5L\le\frac{c_*\log m}{3\varepsilon^2}\le d\qquad(x\in Q_m).
\end{equation}
The balls $B(a,2L)$ are disjoint. In particular, the sum of $M$ errors of order $O(e^{-bL})$ is
\[
 O(Me^{-bL})=O\big(k(m+2)m^{-bL_0}\big)=O(m^{2-bL_0})=o(1).
\]

Fix small $\lambda_0,\eta_0>0$ with $\eta_0<1/10$.
For $x\in Q_m$ we consider reference fields $v\in\mathcal H$ satisfying
\begin{equation}\label{eq:3.5}
 \inf_{w\in\mathcal K}\|v(a+\cdot)-\sigma_aw\|_{H^1(B_{2L})}\le\eta_0
 \qquad(a\in\mathcal C_m),
\end{equation}
and
\begin{equation}\label{eq:3.6}
 \|v\|_{H^1(\Omega_{\rm ext})}\le\eta_0,\qquad
 \Omega_{\rm ext}=\mathbb R^3\setminus\bigcup_a B(a,2L).
\end{equation}
Indeed, let $\chi$ be the rescaling to $B_L$ of a fixed smooth radial cutoff compactly supported in $B_1$, with values in $[0,1]$ and equal to one on $B_{1/2}$.
Put $\chi_0(z)=\chi(2z)$. Then
\[
 \chi_0=1\ \text{on }B_{L/4},\qquad
 \operatorname{supp}\chi_0\subset B_{L/2}\subset\{\chi=1\},\qquad
 L\|\nabla\chi\|_\infty\le C .
\]
For instance, given $w_i\in\mathcal K$ with $1\le i\le n$, set
\[
 v(y)=\sum_a\sigma_a\chi((y-a)/2)w_{i(a)}(y-a).
\]
Then $v\in\mathcal H$ and $v=0$ on $\Omega_{\rm ext}$.
By \eqref{eq:3.3}, for $i=i(a)$, we get that
\[
 \begin{aligned}
 \|v(a+\cdot)-\sigma_aw_i\|_{H^1(B_{2L})}^2
 &\le C\int_{|z|\ge L}\big(|\nabla w_i|^2+(1+L^{-2})w_i^2\big)\,dz\\
 &\le C\int_L^\infty e^{-2\sqrt\mu r}\,dr\le Ce^{-2bL}.
 \end{aligned}
\]
Since the supports are disjoint, the same tail estimate and \eqref{eq:3.1-1} give
\[
 J(v)=\sum_aJ\big(\chi(\cdot/2)w_{i(a)}\big)=Mc+O(Me^{-bL}).
\]

For $|\lambda_i|\le\lambda_0$, let the physical field $U$ coincide with $v$ on $\Omega_{\rm ext}$ and define
\begin{equation}\label{eq:3.7}
 X_a(z)=(1+\lambda_{i(a)}\chi(z))z,\qquad
 U(a+X_a(z))=v(a+z)\quad(|z|\le2L).
\end{equation}
For $i=i(a)$ and $r=|z|$, by calculation, we conclude that
\[
 \begin{aligned}
 DX_a(z)&=(1+\lambda_i\chi)I+\lambda_i z\otimes\nabla\chi,\qquad
 \|DX_a-I\|_\infty\le C\lambda_0,\\
 \frac{d}{dr}\big[r(1+\lambda_i\chi(r))\big]&=1+\lambda_i(\chi+r\chi')\ge1-C\lambda_0>0,\\
 \det DX_a&=(1+\lambda_i\chi)^2\big[1+\lambda_i(\chi+r\chi')\big]\ge (1-C\lambda_0)^3 .
 \end{aligned}
\]
Thus $X_a$ is a radial diffeomorphism which equals the identity outside $B_L$.
The maps $F(a+z)=a+X_a(z)$ on $B(a,2L)$ and $F(y)=y$ on $\Omega_{\rm ext}$
define a global diffeomorphism. Since $i(Oa)=i(a)$ for $O\in\Gamma_k$, there hold
\[
 X_{Oa}(Oz)=OX_a(z),\qquad F(Oy)=OF(y),\qquad U=v\circ F^{-1}\in\mathcal H .
\]
In particular, $v\mapsto U$ is an isomorphism of $\mathcal H$, and
\[
 \begin{aligned}
 \|U\|_{H^1}^2
 &=\int_{\mathbb R^3}\left(|v|^2+|(DF)^{-\mathsf T}\nabla v|^2\right)\det DF\,dy
 =(1+O(\lambda_0))\|v\|_{H^1}^2,\\
 U(a+y)&=v\left(a+\frac{y}{1+\lambda_i}\right)
 \qquad\text{for } |y|\le(1+\lambda_i)L/2 .
 \end{aligned}
\]
For a field $w$, we define its moment by
\[
m_a(w)=\int_{\mathbb R^3}\nabla h(y-a)w(y)\,dy.
\]
We penalize the displacement of the physical peak and the potential integral of the reference peak. Let us define
\begin{equation}\label{eq:3.8}
p_a(v)=\int_{\mathbb R^3}\chi_0(z)G(v(a+z))\,dz-\frac c2,
\end{equation}
and
\begin{equation}\label{eq:3.9}
E(x,\lambda,v)=J(U)+\sum_a\left(|m_a(U)|^2+\frac4c\,p_a(v)^2\right).
\end{equation}
The coefficient $4/c$ absorbs the loss in the ground-state inequality below. For fixed $v$, the scalar penalty is independent of $\lambda$; for fixed $U$, the moment penalty is independent of $\lambda$.

\begin{lemma}\label{lem:scale-max}
Let $x\in Q_m$ and $v\in\mathcal H$ satisfy \eqref{eq:3.5}--\eqref{eq:3.6}. Then
\[
 \widehat E(x,v)=\max_{|\lambda_i|\le\lambda_0}E(x,\lambda,v)
\]
has a unique interior maximizer $\lambda(x,v)$. Both $\lambda$ and
$\widehat E$ are of class $C^1$ near these pairs, and for some $c_1>0$ independent of $m$,
\begin{equation}\label{eq:3.10}
 \widehat E(x,v)\ge E(x,0,v)+c_1\sum_i\lambda_i^2 .
\end{equation}
\end{lemma}

\begin{proof}
Since $U\circ F=v$ and $R<(1-\lambda_0)L/2$, for $i=i(a)$, we have
\[
 \begin{aligned}
 J(U)&=\int_{\mathbb R^3}
  \left[\tfrac12|(DF)^{-\mathsf T}\nabla v|^2-G(v)\right]\det DF\,dy,\\
 m_a(U)&=(1+\lambda_i)^3\int_{\mathbb R^3}
       \nabla h((1+\lambda_i)(y-a))v(y)\,dy .
 \end{aligned}
\]
The finitely many parameters enter only through smooth coefficients and kernels,
including $\chi_0(y-a)$ in $p_a$. Hence $E$ and $E_\lambda$ are of class $C^1$ by \eqref{eq:3.1}.
For any $w\in\mathcal K$, the moment integral vanishes at every scale
if $v(y)$ is replaced by $\sigma_aw(y-a)$. By \eqref{eq:3.5}, one has
\[
 \sum_{j=0}^2|\partial_{\lambda_i}^j m_a(U)|\le C\eta_0.
\]
On $B(a,L/2)$ the integrand of $J(U)$ in the reference variables is
$\frac12(1+\lambda_i)|\nabla v|^2-(1+\lambda_i)^3G(v)$.
By Lemma~\ref{lem:groundstates} and \eqref{eq:3.5}, we have
\[
\begin{aligned}
 \left|\int_{B(a,L/2)}|\nabla v|^2-3c\right|
 +\left|\int_{B(a,L/2)}G(v)-\frac c2\right|&\le C(\eta_0+e^{-bL}),\\
 \int_{B(a,L)\setminus B(a,L/2)}(|\nabla v|^2+|G(v)|)
 &\le C(\eta_0^2+e^{-bL}).
\end{aligned}
\]
The second bound also controls the first two scale derivatives of the
shell integral, since $L|\nabla\chi|\le C$. The $k$ terms in each orbit
coincide by symmetry, and distinct orbits have disjoint dilation supports. Hence
\[
\begin{aligned}
 k^{-1}E_{\lambda_i}
 &=\frac{3c}{2}\big[1-(1+\lambda_i)^2\big]+O(\eta_0+e^{-bL}),\\
 k^{-1}E_{\lambda_i\lambda_i}
 &=-3c(1+\lambda_i)+O(\eta_0+e^{-bL}),\qquad
 E_{\lambda_i\lambda_j}=0\quad(i\ne j).
\end{aligned}
\]
For sufficiently small fixed $\lambda_0$ and $\eta_0$, and for large $L$,
\[
 E_{\lambda_i}|_{\lambda_i=-\lambda_0}>0>
 E_{\lambda_i}|_{\lambda_i=\lambda_0},\qquad E_{\lambda\lambda}=D_{\lambda}^2E=\Big(\frac{\partial^2 E}{\partial\lambda_i\partial\lambda_j}\Big)\le-2c_1kI .
\]
These strict sign and concavity properties persist locally. Hence the maximum
is unique and interior, and the implicit function theorem applies to
$E_\lambda=0$. Taylor's formula at the maximizer gives
$E(x,0,v)\le\widehat E(x,v)-c_1k\sum_i\lambda_i^2$, which proves \eqref{eq:3.10}.
\end{proof}

Unless specified otherwise, $\lambda$ and $U$ are evaluated at this maximizer.

\subsection{Localization of the energy}
\label{sec:localization}

\qquad By \eqref{eq:3.10}, it suffices to estimate $J(v)$ at zero dilation.
To control the cutoff error summed over the $M$ peaks, choose a small $0<\kappa\le1$ and set
\[
 \varphi(r)=
 \begin{cases}
  0,&0\le r\le L/10,\\[2pt]
  \displaystyle\frac{\pi}{2}\frac{e^{\kappa(r-L/10)}-1}{e^{\kappa L/10}-1},
       &L/10<r<L/5,\\[4pt]
  \pi/2,&r\ge L/5 .
 \end{cases}
\]
For $r=|y-a|\le2L$, let us define
\[
 v_a(y)=v(y)\cos\varphi(r),\qquad v_\infty(y)=v(y)\sin\varphi(r).
\]
Extend $v_a$ by zero outside $B(a,2L)$ and set $v_\infty=v$ on $\Omega_{\rm ext}$. Then
\[
 \sum_a v_a^2+v_\infty^2=v^2,\qquad
 \operatorname{supp}v_a\subset\overline B(a,L/5),\qquad
 v_\infty=0\quad\text{on }\bigcup_a B(a,L/10).
\]

\begin{proposition}\label{prop:localization}
Under the hypotheses of Lemma~\ref{lem:scale-max}, there holds
$\int_{\mathbb R^3}G(v_a)\,dx>0$ for every $a$, and there exist constants $c_2,b,C>0$ independent of $m$ such that
\begin{equation}\label{eq:3.11}
\begin{aligned}
\widehat E(x,v)-Mc+CM e^{-bL}
\ge{}&c_2\|v_\infty\|_{H^1}^2
+c_2\sum_i\lambda_i^2\\
&+\sum_a\left[
\tfrac12\bigl(J_{\max}(v_a)-c\bigr)
+|m_a(v)|^2
+\frac2c p_a(v)^2
\right].
\end{aligned}
\end{equation}
Consequently, if $bL_0>2$, $m\to\infty$ and $\widehat E\le Mc+o(1)$, then
\[
 \begin{aligned}
 &\max_a\inf_{w\in\mathcal K}
   \|v(a+\cdot)-\sigma_aw\|_{H^1(B_{2L})}
    +\|v\|_{H^1(\Omega_{\rm ext})}+\max_i|\lambda_i|\to0,\\
 &\max_a\inf_{w\in\mathcal K}
   \|U(a+\cdot)-\sigma_aw\|_{H^1(B_{2L})}
    +\|U\|_{H^1(\Omega_{\rm ext})}\to0 .
 \end{aligned}
\]
\end{proposition}

\begin{proof}
\textbf{Step 1. The energy of one peak.}
For $w\in H^1(\mathbb R^3)$ with $B=\int_{\mathbb R^3}G(w)\,dy>0$, put $A=\frac12\|\nabla w\|_2^2$,
$t=(2B/c)^{1/3}$ and $s=J_{\max}(w)/c$. By
\eqref{eq:3.2} and \eqref{eq:ground-level}, we have 
\[
 s\ge1,\qquad c^2s^2=\frac{4A^3}{27B},\qquad
 B=\frac c2t^3,\qquad A=\frac{3c}{2}ts^{2/3}.
\]
For some $\xi\in[1,s]$, we get
\[
 \begin{aligned}
 J(w)-c
 &=\frac{3c}{2}t(s^{2/3}-1)-\frac c2(t-1)^2(t+2)\\
 &=t\,\xi^{-1/3}\bigl(J_{\max}(w)-c\bigr)
  -\frac{2(t+2)}{(t^2+t+1)^2}\frac1c\left(B-\frac c2\right)^2 .
 \end{aligned}
\]
As $(t,s)\to(1,1)$, the two coefficients $t\,\xi^{-1/3}$ and
$2(t+2)/(t^2+t+1)^2$ tend to $1$ and $2/3$, respectively. Thus, near $(1,1)$, there holds
\begin{equation}\label{eq:3.12}
J(w)\ge c+\frac12\bigl(J_{\max}(w)-c\bigr)
-\frac1c\left(\int_{\mathbb R^3}G(w)\,dy-\frac c2\right)^2 .
\end{equation}
Let $w_a\in\mathcal K$ attain the infimum in \eqref{eq:3.5}.
If $\kappa L\ge10$, then $|\varphi'|\le C$. By Lemma~\ref{lem:groundstates}, we have 
\[
\begin{aligned}
 &\|v_a(a+\cdot)-\sigma_aw_a\|_{H^1}
      +\|v_\infty\|_{H^1(B(a,2L))}\le C\eta_0+C\|w_a\|_{H^1(\mathbb R^3\setminus B_{L/10})}
 \le C(\eta_0+e^{-bL}).
\end{aligned}
\]
Since \begin{equation}
|G(u)-G(w)|\le C|u-w|(|u|+|w|+|u|^5+|w|^5)
\end{equation}
and $G$ is
even, by H\"older's inequality and \eqref{eq:3.2}, we have  
\[
 \begin{aligned}
 \left|\|\nabla v_a\|_2^2-3c\right|
    +\left|\int_{\mathbb R^3}G(v_a)\,dy-\frac c2\right|
 &\le C(\eta_0+e^{-bL}),\\
 \int_{\mathbb R^3}G(v_a)\,dy&\ge c/4,\qquad
 J_{\max}(v_a)=c+O(\eta_0+e^{-bL}), 
 \end{aligned}
\]
uniformly with respect to $a$. Hence \eqref{eq:3.12} applies to each $v_a$.

\textbf{Step 2. The localization error.}
For $L/10<r<L/5$, direct computation gives
\[
 \varphi'(r)=\kappa\varphi(r)+
 \frac{\pi\kappa}{2(e^{\kappa L/10}-1)}
 \le C\kappa\big(\sin\varphi(r)+e^{-\kappa L/10}\big).
\]
On $B(a,2L)$, we have
\[
 |\nabla v_a|^2+|\nabla v_\infty|^2
 =|\nabla v|^2+v^2|\varphi'(r)|^2 .
\]
By \eqref{eq:3.5}--\eqref{eq:3.6}, we have $\|v\|_{H^1}^2\le CM$. Thus
\[
 \sum_a\|\nabla v_a\|_2^2+\|\nabla v_\infty\|_2^2
 \le\|\nabla v\|_2^2+C\kappa^2\|v_\infty\|_2^2+CM e^{-\kappa L/5}.
\]
On each ball, \eqref{eq:3.1-1} gives
\[
 \begin{aligned}
 G(v)-G(v_a)
 &=\int_{|v_a|}^{|v|}g(t)\,dt
 \le-\frac{\nu}{2}(v^2-v_a^2)+C(v^6-v_a^6)\le-\frac{\nu}{2}v_\infty^2+C|v|^4v_\infty^2.
 \end{aligned}
\]
The same estimate holds on $\Omega_{\rm ext}$ with $v_a=0$. Cover
$\operatorname{supp}v_\infty$ by unit balls $B_1$ meeting this support
with bounded overlap. Each such ball meets at most one $B(a,2L)$ and satisfies
$\operatorname{dist}(B,\mathcal C_m)\ge L/10-2$. Hence
\[
 \|v\|_{H^1(B)}
 \le 2\eta_0+\sup_{w\in\mathcal K}\|w\|_{H^1(\{|y|\ge L/10-2\})}
 \le 2\eta_0+Ce^{-bL}\le\eta
\]
provided that $\eta_0$ is small and $L$ is large. It follows that
\begin{equation}\label{eq:3.13}
 \int_{\mathbb R^3}|v|^4v_\infty^2\,dy
 \le\sum_B\|v\|_{L^6(B)}^4\|v_\infty\|_{L^6(B)}^2
 \le C\eta^4\|v_\infty\|_{H^1}^2 .
\end{equation}
Choosing $\kappa$ and then $\eta$ sufficiently small, we obtain
\[
 \begin{aligned}
 J(v)-\sum_a J(v_a)
 &\ge \frac12\|\nabla v_\infty\|_2^2+
  \left(\frac{\nu}{2}-C\kappa^2\right)\|v_\infty\|_2^2
      -C\eta^4\|v_\infty\|_{H^1}^2-CM e^{-\kappa L/5}\\
 &\ge c_3\|v_\infty\|_{H^1}^2-CM e^{-bL}
 \end{aligned}
\]
with $c_3>0$ and $0<b\le\kappa/5$ independent of $m,L_0,\varepsilon$.

\textbf{Step 3. The scalar penalty.}
Since $\chi_0(\cdot-a)=1$ on $\operatorname{supp}v_a$, then
\[
 \delta_a:=\int_{\mathbb R^3}G(v_a)\,dy-\frac c2-p_a(v)
 =\int_{B(a,L/2)}\chi_0(y-a)\big(G(v_a)-G(v)\big)\,dy .
\]
By \eqref{eq:3.1}, we have $|G(v_a)-G(v)|\le C(1+|v|^4)v_\infty^2$ on $B(a,2L)$.
Using Step~1, \eqref{eq:3.13} and the disjointness of the balls, we obtain
\[
 \begin{aligned}
 |\delta_a|
 &\le C\big(1+\|v\|_{L^6(B(a,2L))}^4\big)
                  \|v_\infty\|_{H^1(B(a,2L))}^2
 \le C(\eta_0+e^{-bL})^2,\\
 \sum_a|\delta_a|
 &\le C\int_{\mathbb R^3}(1+|v|^4)v_\infty^2\,dy
 \le C\|v_\infty\|_{H^1}^2,\\
 \sum_a\delta_a^2
 &\le\max_a|\delta_a|\sum_a|\delta_a|
 \le C\eta^2\|v_\infty\|_{H^1}^2 .
 \end{aligned}
\]
Here $\|u\|_{L^6(B(a,2L))}\le C\|u\|_{H^1(B(a,2L))}$ uniformly for
$L\ge1$, by scaling. By \eqref{eq:3.12}, we deduce that
\[
 \begin{aligned}
 J(v_a)-c+\frac4c p_a(v)^2
 &\ge\frac12(J_{\max}(v_a)-c)
        +\frac1c\big(4p_a(v)^2-(p_a(v)+\delta_a)^2\big)\\
 &\ge\frac12(J_{\max}(v_a)-c)+\frac2c p_a(v)^2-\frac2c\delta_a^2 .
 \end{aligned}
\]
Summing these estimates and applying Step~2 together with \eqref{eq:3.9}--\eqref{eq:3.10},
we obtain \eqref{eq:3.11} with $c_2=\min\{c_1,c_3/2\}$, provided that $C\eta^2\le c_3/2$.

\textbf{Step 4. Convergence to centered profiles.}
Since $Me^{-bL}=k(m+2)m^{-bL_0}\le Cm^{2-bL_0}=o(1)$, the bound
$\widehat E\le Mc+o(1)$ and \eqref{eq:3.11} imply
\[
 \|v_\infty\|_{H^1}^2+\max_i\lambda_i^2
   +\max_a\big(J_{\max}(v_a)-c+|m_a(v)|^2+p_a(v)^2\big)=o(1).
\]
By Step~3 and \eqref{eq:3.2}, we infer that 
\[
 \begin{aligned}
 \int_{\mathbb R^3}G(v_a)\,dy&=\frac c2+p_a(v)+\delta_a=\frac c2+o(1),\\
 \|\nabla v_a\|_2^6
 &=54J_{\max}(v_a)^2\int_{\mathbb R^3}G(v_a)\,dy
 =27c^3+o(1),
 \end{aligned}
\]
uniformly with respect to $a$. Since $v_a=v$ on $B(a,R)$ for $L>10R$, we deduce that
\[
 \begin{aligned}
 \int_{\mathbb R^3}\sigma_av_a(a+z)\nabla h(z)\,dz
   &=\sigma_a m_a(v)=o(1),\\
 \int_{\mathbb R^3}\sigma_av_a(a+z)h(z)\,dz
   &\ge\inf_{w\in\mathcal K}\int_{\mathbb R^3}wh\,dz-\eta_0\|h\|_2>0 .
 \end{aligned}
\]
Applying Lemma~\ref{lem:center} along a sequence of centers maximizing the
distance gives
\[
 \max_a\operatorname{dist}_{H^1}(\sigma_av_a(a+\cdot),\mathcal K)\to0 .
\]
On $B(a,2L)$ we have $v-v_a=v_\infty\tan(\varphi/2)$ and
$|(\tan(\varphi/2))'|=|\varphi'|/(1+\cos\varphi)\le C$. Thus
\[
 \max_a\|v-v_a\|_{H^1(B(a,2L))}+\|v\|_{H^1(\Omega_{\rm ext})}
      \le C\|v_\infty\|_{H^1}=o(1).
\]
For $\psi\in C_c^\infty(\mathbb R^3)$ and $w\in\mathcal K$, \eqref{eq:3.7}
and $|X_a^{-1}(z)-z|\le C|\lambda_{i(a)}|\,|z|$, we have that
\[
 \|w\circ X_a^{-1}-w\|_{H^1}
 \le C\|w-\psi\|_{H^1}+C_\psi\max_i|\lambda_i|.
\]
Covering the compact set $\mathcal K$ by finitely many $H^1(\mathbb{R}^3)$ balls of
arbitrarily small radius centered at smooth compactly supported functions gives
convergence to zero uniformly with respect to $a$ and $w$. Now $U=v$ on
$\Omega_{\rm ext}$ and
\[
 \|U(a+\cdot)-\sigma_aw\|_{H^1(B_{2L})}
 \le C\|v(a+\cdot)-\sigma_aw\|_{H^1(B_{2L})}+o(1).
\]
Taking the infimum over $w$ and then the maximum over $a$ completes the proof.
\end{proof}

\subsection{Compactness for a fixed configuration size}
\label{sec:fixed-compactness}

\qquad Let $m_a=m_a(U)$ and $p_a=p_a(v)$. On
$\operatorname{supp}\chi_0$ the substitution $y=a+(1+\lambda_i)z$ with
$i=i(a)$ gives
\begin{equation}\label{eq:3.14}
 p_a+\frac c2=\int_{\mathbb R^3}K_a(y)G(U(y))\,dy,\qquad
 K_a(y)=(1+\lambda_i)^{-3}\chi_0\left(\frac{y-a}{1+\lambda_i}\right).
\end{equation}
\begin{lemma}\label{lem:fixed-compactness}
Fix a sufficiently large $m$. Suppose that $(x_j,v_j)\in Q_m\times\mathcal H$
satisfies \eqref{eq:3.5}--\eqref{eq:3.6} and
$\|\widehat E_v(x_j,v_j)\|_{\mathcal H^*}\to0$. Then a subsequence
converges strongly in $\mathbb R^n\times\mathcal H$.
\end{lemma}

\begin{proof}
At the maximizing scale, $\widehat E_v=E_v$, since $E_\lambda=0$.
For $\varphi\in\mathcal H$ there holds
$(v+t\varphi\circ F)\circ F^{-1}=U+t\varphi$. Thus
\[
 \begin{aligned}
 \langle\widehat E_v,\varphi\circ F\rangle
 &=\int_{\mathbb R^3}\left[\nabla U\cdot\nabla\varphi
   -\Big(1-\frac8c\sum_a p_aK_a\Big)g(U)\varphi\right]dy+2\sum_a m_a\cdot\int_{\mathbb R^3}\nabla h(y-a)\varphi\,dy .
 \end{aligned}
\]
For $O\in\Gamma_k$, we have $K_{Oa}(Oy)=K_a(y)$, $p_{Oa}=p_a$ and $m_{Oa}=Om_a$.
Hence the right-hand side is unchanged if any $\varphi\in H^1$ is replaced by
$P\varphi$. Since $\|(P\varphi)\circ F\|_{H^1}\le C\|\varphi\|_{H^1}$, then
\begin{equation}\label{eq:3.15}
 \left\|-\Delta U-\Big(1-\frac8c\sum_a p_aK_a\Big)g(U)
       +2\sum_a m_a\cdot\nabla h(\cdot-a)\right\|_{H^{-1}}
 \le C\|\widehat E_v\|_{\mathcal H^*}.
\end{equation}

Put $\lambda_j=\lambda(x_j,v_j)$ and $U_j=v_j\circ F_j^{-1}$.
By \eqref{eq:3.5}--\eqref{eq:3.7},
$\|U_j\|_{H^1}^2\le C\|v_j\|_{H^1}^2\le CM$. Passing to a subsequence, we may assume that
\[
 (x_j,\lambda_j)\to(x,\lambda),\qquad U_j\rightharpoonup U\ \text{in }H^1,
 \qquad U_j\to U\ \text{in }L^2_{\rm loc}.
\]
By \eqref{eq:3.15}, we conclude that
\[
 \begin{aligned}
 -\Delta U_j&=C_jg(U_j)+S_j+o_{H^{-1}}(1),\\
 C_j&=1-\frac8c\sum_a p_aK_a,\qquad
 S_j=-2\sum_a m_a\cdot\nabla h(\cdot-a),
 \end{aligned}
\]
where all quantities on the right-hand side are evaluated at $(x_j,v_j)$. By \eqref{eq:3.1-1},
$\|C_j\|_\infty+\|S_j\|_2\le C_m$.

\textbf{Step 1. The exterior estimate.}
Choose $R_0>2$ such that $\bigcup_a B(a,2L)\subset B_{R_0-1}$ for all $j$.
Outside $B_{R_0-1}$ we have $C_j=1$, $S_j=0$ and $U_j=v_j$.
Applying Sobolev's inequality with a cutoff vanishing on $B_{R_0-1}$
and equal to one outside $B_{R_0}$, we obtain
\[
 \|U_j\|_{L^6(|y|>R_0)}
 \le C\|v_j\|_{H^1(|y|>R_0-1)}\le C\eta_0.
\]
For $R>R_0$, let $0\le\zeta_R\le1$ vanish on $B_R$, equal one outside
$B_{2R}$ and satisfy $|\nabla\zeta_R|\le C/R$. Put $z=\zeta_RU_j$.
Testing with $\zeta_R^2U_j$ and using \eqref{eq:3.1-1} gives
\[
 \begin{aligned}
 \|\nabla z\|_2^2
 &=\int_{\mathbb R^3}\zeta_R^2U_jg(U_j)\,dy
    +\int_{\mathbb R^3}U_j^2|\nabla\zeta_R|^2\,dy+o_j(1)\\
 &\le-\nu\|z\|_2^2+C\|U_j\|_{L^6(|y|>R)}^4\|z\|_6^2
          +C\eta_0^2/R^2+o_j(1)\\
 &\le-\nu\|z\|_2^2+C\eta_0^4\|\nabla z\|_2^2+C\eta_0^2/R^2+o_j(1).
 \end{aligned}
\]
Taking $C\eta_0^4\le1/2$ and using local $L^2$ convergence, we obtain
\[
 \begin{aligned}
 \limsup_{j\to\infty}\|U_j\|_{H^1(|y|>2R)}^2\le C\eta_0^2/R^2,
 \limsup_{j\to\infty}\|U_j-U\|_2^2\le C\eta_0^2/R^2+2\|U\|_{L^2(|y|>2R)}^2\to0
 \quad(R\to\infty).
 \end{aligned}
\]

\textbf{Step 2. Strong convergence.}
Testing with $U_j-U$, by weak convergence and \eqref{eq:3.1} we obtain
\[
 \begin{aligned}
 \|\nabla(U_j-U)\|_2^2
 &=\int_{\mathbb R^3}\big(C_jg(U_j)+S_j\big)(U_j-U)\,dy+o_j(1)\\
 &\le \big(C_m C_\epsilon\|U_j\|_2+\|S_j\|_2\big)\|U_j-U\|_2
      +C_m\epsilon\|U_j\|_6^5\|U_j-U\|_6+o_j(1).
 \end{aligned}
\]
Letting $j\to\infty$ and then $\epsilon\downarrow0$ gives
$U_j\to U$ in $H^1$. Since $F_j\to F$ in $C^1(\overline B_{R_0})$
and $F_j=F=\mathrm{id}$ outside $B_{R_0}$, for $\psi\in C_c^\infty(\mathbb R^3)$ there holds
\[
 \begin{aligned}
 \|v_j-U\circ F\|_{H^1}
 &\le C\|U_j-U\|_{H^1}+2C\|U-\psi\|_{H^1}
                  +\|\psi\circ F_j-\psi\circ F\|_{H^1},\\
 \limsup_{j\to\infty}\|v_j-U\circ F\|_{H^1}
 &\le 2C\|U-\psi\|_{H^1}.
 \end{aligned}
\]
The conclusion follows by a density argument.
\end{proof}

\section{Proofs of Theorems~\ref{thm:1.1} and~\ref{thm:1.2}}
\label{sec:proof11}

\subsection{The derivative with respect to the positions}
\label{sec:position-derivative}

\qquad For a field $u$, we define its stress tensor by
\begin{equation}\label{eq:stress}
T(u)=\nabla u\otimes\nabla u
-\left(\frac12|\nabla u|^2-G(u)\right)I .
\end{equation}
For each center $a\in\mathbb R^3$, let $V_a$ denote its Voronoi cell and set
\begin{equation}\label{eq:4.1}
F_a=\int_{\partial V_a}T(u)\nu\,dS,
\qquad
D_x(\xi)=\sum_aF_a\cdot(D_xa)\xi ,
\end{equation}
where $\nu$ is the outward unit normal and $\dot a=(D_xa)\xi$.
Proposition~\ref{prop:force-derivative} identifies $\widehat E_x$ with $D_x$ provided that $\widehat E_v=0$ and $\widehat E\le Mc+o(1)$.

\begin{proposition}\label{prop:descent}
Let $R^*,r_*,R_b$ be chosen as in Appendix~\ref{app:A}, and consider
$m\to\infty$ with $x\in Q_m$. Let $u$ be a $\Gamma_k$-invariant continuous,
decaying weak solution of $-\Delta u=g(u)$ outside $\bigcup_aB(a,R_b)$ such that
\[
|u|\le r_*,\qquad
u=\sigma_aw_a(R_b)(1+o(1))\ \text{on}\ \partial B(a,R_b),\quad w_a\in\mathcal K,
\]
uniformly on all boundary spheres. Then, for all sufficiently large $m$, the following holds:
\begin{enumerate}[label=$(\arabic*)$]
\item If $x\in\partial Q_m$, then there exists a velocity $\xi$ such that
\[
D_x(\xi)<0,\qquad \xi\cdot\nu\ge0
\quad\text{for every outward unit normal of a face containing }x .
\]
\item If $D_x=0$, then $F_a=0$ for every center $a$.
\end{enumerate}
\end{proposition}

For fixed $m$, choose $R$ such that $\bigcup_a B(a,R_b)\subset B_R$.
By \eqref{eq:small-slope}, Kato's inequality and exterior comparison, we have
\[
 (-\Delta+\mu)|u|\le0,\qquad
 |u(y)|\le\max_{\partial B_R}|u|\,\frac R{|y|}
       e^{-\sqrt\mu(|y|-R)}\quad (|y|\ge R).
\]
For $|y|>R+2$, interior estimates give
\[
 |\nabla u(y)|\le C\sup_{B(y,1)}(|u|+|g(u)|)
       \le C_m|y|^{-1}e^{-\sqrt\mu |y|}.
\]
Hence the integrals in \eqref{eq:4.1} converge.
Proposition~\ref{prop:descent} is proved in Appendices~\ref{app:A} and~\ref{app:B}.

\begin{lemma}\label{lem:exterior-asymptotics}
Let $m\to\infty$ and consider pairs $(x,v)$ as in Lemma~\ref{lem:scale-max} such that
\[
\widehat E_v=0,\qquad
\widehat E\le Mc+\varepsilon_m,\qquad \varepsilon_m\to0 .
\]
Then there exist $w_a\in\mathcal K$ and a fixed $R_b$, depending only on the
nonlinearity and $h$, with
\[
\operatorname{supp}h\subset B_{R_b},\qquad
2\max_{w\in\mathcal K}w(R_b)<r_*,
\]
such that, for every fixed $R>0$,
\begin{equation}\label{eq:4.2}
\max_a\|U(a+\cdot)-\sigma_aw_a\|_{H^1(B_R)}\to0,
\qquad
\max_a|m_a|\to0,
\end{equation}
\[
\max_a\|U(a+\cdot)-\sigma_aw_a\|_{C^1(B_R)}\to0,
\]
\begin{equation}\label{eq:4.3}
\limsup_{m\to\infty}
\sup_{\min_a|y-a|\ge R}|U(y)|
\le\max_{w\in\mathcal K}w(R).
\end{equation}
In particular, the hypothesis of Proposition~\ref{prop:descent} on
$\partial B(a,R_b)$ holds uniformly with respect to $a$, with a common $R_b$.
\end{lemma}

\begin{proof}
Choose $R_b$ as in Appendix~\ref{app:A} such that $\operatorname{supp}h\subset B_{R_b}$. By Proposition~\ref{prop:localization},
for suitable $w_a\in\mathcal K$, we have
\[
 \begin{aligned}
 \frac2c\sum_a p_a^2&\le \varepsilon_m+CMe^{-bL}
 \le\varepsilon_m+Cm^{2-bL_0}=o(1),\\
 \max_a\|U(a+\cdot)-\sigma_aw_a\|_{H^1(B_{2L})}
 &+\|U\|_{H^1(\Omega_{\rm ext})}=o(1).
 \end{aligned}
\]
Since $\int_{\mathbb R^3}\nabla h\,w_a\,dx=0$, this yields \eqref{eq:4.2}, because
\[
 |m_a|\le\|\nabla h\|_2\|U(a+\cdot)-\sigma_aw_a\|_{L^2(B_{R_b})}.
\]
By \eqref{eq:3.15} and $\widehat E_v=0$, we have
\[
 -\Delta U=\left(1-\frac8c\sum_a p_aK_a\right)g(U)
                 -2\sum_a m_a\cdot\nabla h(\cdot-a) .
\]
Both sums are $o(1)$ in $L^\infty$, by the disjointness of the balls $B(a,L)$.
For fixed $R>0$, Lemma~\ref{lem:uniform-regularity} and \eqref{eq:4.2}
on $B_{R+2}$ imply
\[
 \max_a\|U(a+\cdot)-\sigma_aw_a\|_{C^{1,1/6}(\overline B_R)}
 \le C_R .
\]
Compactness in $C^1(\overline B_R)$ together with the $H^1$ convergence yields the
asserted $C^1$ convergence. The same lemma gives $U(y)\to0$ as
$|y|\to\infty$ for each fixed $m$.

To prove \eqref{eq:4.3}, choose $y_m$ such that
$\ell_m=\min_a|y_m-a|=|y_m-a_m|\ge R$ and pass to a subsequence
along which $|U(y_m)|$ tends to its upper limit.
If $(\ell_m)$ is bounded, then by monotonicity, we have
\[
 |U(y_m)|\le w_{a_m}(\ell_m)+o(1)\le\max_{w\in\mathcal K}w(R)+o(1).
\]
Otherwise, we pass to a further subsequence with $\ell_m\to\infty$. Since
$d-4L\ge L>4$, the only ball $B(a,2L)$ that $B(y_m,2)$ can meet is
$B(a_m,2L)$. The source term vanishes on $B(y_m,2)$ once $\ell_m>R_b+2$.
Thus by \eqref{eq:3.3} and Lemma~\ref{lem:uniform-regularity}, we deduce that
\[
 \begin{aligned}
 \|U\|_{H^1(B(y_m,2))}
 &\le o(1)+\|w_{a_m}\|_{H^1(\mathbb R^3\setminus B_{\ell_m-2})}
 \le o(1)+Ce^{-\sqrt\mu(\ell_m-2)},\\
 |U(y_m)|&\le C\|U\|_{H^1(B(y_m,2))}=o(1).
 \end{aligned}
\]
This subsequence argument proves \eqref{eq:4.3}.
Finally, we conclude that
\[
 \begin{aligned}
 \sup_{\min_a|y-a|\ge R_b}|U(y)|
 &\le\max_{w\in\mathcal K}w(R_b)+o(1)<r_*,\\
 \max_a\sup_{|z|=R_b}\left|\frac{U(a+z)}{\sigma_aw_a(R_b)}-1\right|
 &\le\frac{\max_a\|U(a+\cdot)-\sigma_aw_a\|_{C^1(\overline B_{R_b})}}
              {\min_{w\in\mathcal K}w(R_b)}=o(1).
 \end{aligned}\qedhere
\]
\end{proof}

\begin{proposition}\label{prop:force-derivative}
Fix any sequence $\varepsilon_m\ge0$ tending to zero. For all sufficiently large
$m$, suppose that a pair as in Lemma~\ref{lem:scale-max} satisfies
\[
\widehat E_v=0,\qquad \widehat E\le Mc+\varepsilon_m .
\]
Then
\begin{equation}\label{eq:4.4}
p_a=0\quad\text{for all }a,\qquad
-\Delta U-g(U)=-2\sum_a m_a\cdot\nabla h(\cdot-a),
\end{equation}
and $\widehat E_x=D_x$ for the forces computed from $U$.
Moreover, Proposition~\ref{prop:descent} applies to $U$ with a common $R_b$.
If $\widehat E_x=0$, then all $m_a$ vanish and $U$ solves the
truncated equation.
\end{proposition}

\begin{proof}
\textbf{Step 1. Elimination of the scale penalty.}

By Lemma~\ref{lem:uniform-regularity}, $U\in W^{2,p}_{\rm loc}(\mathbb R^3)$
for every $1<p<\infty$. We vary $(x_t,\lambda_t)$ smoothly through $(x,\lambda)$,
keeping $U$ fixed by taking $v_t=U\circ F_t\in\mathcal H$. Let $B$ be a ball
containing the supports of $F_t-\mathrm{id}$ for small $|t|$. By approximation in $H^2(B)$, we have
\[
 \dot v_t=(\nabla U\circ F_t)\cdot\dot F_t,\qquad
 \|\dot v_t\|_{H^1}\le C_B\|U\|_{H^2(B)}\|\dot F_t\|_{W^{1,\infty}} .
\]
Since $E_v=\widehat E_v=0$ and $E_\lambda=0$ at $t=0$, direct computation gives
\[
 \left.\frac{d}{dt}E(x_t,\lambda_t,v_t)\right|_{t=0}
 =E_x[\dot x_0]+E_\lambda[\dot\lambda_0]+E_v[\dot v_0]
 =\widehat E_x[\dot x_0].
\]

For $i=i(a)$ put $z=(y-a)/(1+\lambda_i)$. By \eqref{eq:3.14}, we get that
\[
 \begin{aligned}
 K_a(y)&=(1+\lambda_i)^{-3}\chi_0(z),\qquad
 \partial_{\lambda_i}z=-\frac{z}{1+\lambda_i},\\
 \partial_{\lambda_i}K_a
 &=-\frac{3K_a}{1+\lambda_i}
 -\frac{z\cdot\nabla\chi_0(z)}{(1+\lambda_i)^4},\\
 \left.\partial_{\lambda_i}p_a\right|_U
 &=\int_{\mathbb R^3}(\partial_{\lambda_i}K_a)G(U)\,dy\\
 &=-\frac{3(p_a+c/2)}{1+\lambda_i}
 -\frac1{1+\lambda_i}\int_{\mathbb R^3} z\cdot\nabla\chi_0(z)\,G(v(a+z))\,dz .
 \end{aligned}
\]
It follows from Proposition~\ref{prop:localization} and the uniform decay that
\[
 \max_a\|v(a+\cdot)\|_{H^1(B_{L/2}\setminus B_{L/4})}
 \le o(1)+\sup_{w\in\mathcal K}\|w\|_{H^1(\mathbb R^3\setminus B_{L/4})}
 =o(1).
\]
Since $|z\cdot\nabla\chi_0|\le C$, \eqref{eq:3.1-1} and Sobolev's
inequality on the rescaled annulus yield
\[
 \begin{aligned}
 \left|\int_{\mathbb R^3}z\cdot\nabla\chi_0(z)\,G(v(a+z))\,dz\right|
 &\le C\int_{L/4\le|z|\le L/2}(|v(a+z)|^2+|v(a+z)|^6)\,dz=o(1),\\
 \left.\partial_{\lambda_i}p_a\right|_U
 &=-\frac{3c}{2(1+\lambda_i)}+o(1)<0.
 \end{aligned}
\]
All $k$ summands in one orbit coincide. Taking $\dot x_0=0$ and varying only
$\lambda_i$, we obtain
\[
 \begin{aligned}
 0&=\frac{d}{d\lambda_i}E(x,\lambda,U\circ F)
   =\frac8c\sum_{a':\,i(a')=i}p_{a'}\left.\partial_{\lambda_i}p_{a'}\right|_U
   =\frac{8k}c p_a\left.\partial_{\lambda_i}p_a\right|_U .
 \end{aligned}
\]
Hence all $p_a$ vanish, and the equation for $U$ in the proof of
Lemma~\ref{lem:exterior-asymptotics} reduces to \eqref{eq:4.4}.

\textbf{Step 2. Forces and the translation penalty.}
By \eqref{eq:4.4} and Lemma~\ref{lem:exterior-asymptotics}, $U$ satisfies
the hypotheses of Proposition~\ref{prop:descent}. In the weak sense, there holds
\[
 \begin{aligned}
 \operatorname{div}T(U)
 &=D^2U\nabla U+(\Delta U)\nabla U-\tfrac12\nabla|\nabla U|^2+g(U)\nabla U\\
 &=(\Delta U+g(U))\nabla U
 =2\sum_a(m_a\cdot\nabla h(\cdot-a))\nabla U .
 \end{aligned}
\]
Since $2R_b<d$, we have $B(a,R_b)\subset V_a$. Moreover, for fixed $m$,
\[
 \left|\int_{V_a\cap\partial B_{\widetilde R}}T(U)\nu\,dS\right|
 \le C\widetilde R^2\sup_{\partial B_{\widetilde R}}(|\nabla U|^2+|U|^2)
 \le C_m e^{-2\sqrt\mu\widetilde R}\longrightarrow0 .
\]
The divergence theorem on $V_a\cap B_{\widetilde R}$ then gives
\begin{equation}\label{eq:4.5}
F_a=\int_{V_a}\operatorname{div}T(U)\,dy
=2\sum_{j=1}^3(m_a)_j
\int_{\mathbb{R}^3} h_j(y-a)\nabla U(y)\,dy .
\end{equation}
For $\dot a=(D_xa)\xi$, integration by parts yields
\[
 \begin{aligned}
 D_a|m_a(U)|^2[\dot a]
 &=-2\sum_{i,j=1}^3(m_a)_i\dot a_j
          \int_{\mathbb R^3}h_{ij}(y-a)U(y)\,dy\\
 &=2\sum_{i,j=1}^3(m_a)_i\dot a_j
          \int_{\mathbb R^3}h_i(y-a)\partial_jU(y)\,dy
   =F_a\cdot\dot a .
 \end{aligned}
\]
Taking $\dot x_0=\xi$ and $\dot\lambda_0=0$ in Step~1 and using $p_a=0$, we obtain
\[
 \widehat E_x[\xi]
 =\sum_aD_a|m_a(U)|^2[(D_xa)\xi]
 =\sum_a F_a\cdot(D_xa)\xi=D_x(\xi).
\]
If $\widehat E_x=0$, then $F_a=0$ by Proposition~\ref{prop:descent}(2). By
\eqref{eq:3.4} and \eqref{eq:4.2}, we have
\[
 \begin{aligned}
 \left|\int_{\mathbb R^3}h_j(y-a)\partial_lU(y)\,dy
           -\sigma_a\beta(w_a)\delta_{jl}\right|
 &\le\|h_j\|_2\|U(a+\cdot)-\sigma_aw_a\|_{H^1(B_{R_b})}=o(1).
 \end{aligned}
\]
Thus \eqref{eq:4.5} yields that, uniformly with respect to $a$,
\[
 0=|F_a|\ge (2\beta(w_a)-o(1))|m_a|\ge\beta_0|m_a|.
\]
Hence $m_a=0$ for all $a$ and $-\Delta U=g(U)$.
\end{proof}

\subsection{A local minimax characterization}
\label{sec:minimax}

\qquad Fix $w\in\mathcal K$ and set
\[
w_L(z)=\chi(10z)w(z),\qquad
Q_m\longrightarrow\mathcal H,\quad
x\longmapsto v^0(x)=\sum_a\sigma_aw_L(\cdot-a(x)).
\]
This map is continuous from $Q_m$ to $H^1$. By \eqref{eq:3.3}, we have
\[
 \operatorname{supp}w_L\subset\overline B_{L/10},\qquad
 \|w_L-w\|_{H^1}^2\le C\int_{L/20}^\infty e^{-2\sqrt\mu r}\,dr
 \le Ce^{-2bL},
\]
since $b\le\sqrt\mu/20$.
Thus \eqref{eq:3.5}--\eqref{eq:3.6} hold for large $m$.
On $\operatorname{supp}w_L$, we have $\chi=\chi_0=1$; hence the dilation is affine
on each peak, and radiality gives $m_a(U)=0$ at every scale.
By disjointness and \eqref{eq:scaling}, for $i=i(a)$ there holds
\[
 \begin{aligned}
 p_a(v^0)&=\int_{\mathbb R^3}G(w_L)\,dz-\frac c2=O(e^{-bL}),\\
 k^{-1}E_{\lambda_i}(x,\lambda,v^0)
 &=\frac12\|\nabla w_L\|_2^2-3(1+\lambda_i)^2\int_{\mathbb R^3}G(w_L)\,dz .
 \end{aligned}
\]
Since $\|\nabla w_L\|_2^2=3c+O(e^{-bL})$, the maximizing scales satisfy
\[
 1+\lambda_i=\left(\frac{\|\nabla w_L\|_2^2}
 {6\int_{\mathbb R^3}G(w_L)\,dz}\right)^{1/2}=1+O(e^{-bL}).
\]
Consequently, by \eqref{eq:3.2} and \eqref{eq:ground-level}, we have
\[
 \begin{aligned}
 H_m:=\widehat E(x,v^0(x))
 &=MJ_{\max}(w_L)
 +\frac{4M}c\left(\int_{\mathbb R^3}G(w_L)\,dz-\frac c2\right)^2,\\
 0\le H_m-Mc&\le CMe^{-bL}\le Cm^{2-bL_0}=o(1).
 \end{aligned}
\]

Set
\[
 N_m=\left\{(x,v)\in Q_m\times\mathcal H:
 \text{\eqref{eq:3.5}--\eqref{eq:3.6} hold and }
 \widehat E(x,v)\le H_m\right\}.
\]
As $(x_j,v_j)\to(x,v)$, continuity of translations gives
$v_j(a(x_j)+\cdot)\to v(a(x)+\cdot)$ in $H^1(\mathbb{R}^3)$. The exterior indicators
converge almost everywhere since the boundary spheres have measure zero.
Thus the left sides of \eqref{eq:3.5}--\eqref{eq:3.6} are continuous by
strong convergence and dominated convergence for the fixed limit $v$.
By Lemma~\ref{lem:scale-max}, $N_m$ is closed.
From Proposition~\ref{prop:localization}, we have
\[
 \begin{aligned}
 Mc-CMe^{-bL}&\le\inf_{N_m}\widehat E\le H_m,\\
 \sup_{(x,v)\in N_m}\Big(
 \max_a\inf_{w\in\mathcal K}\|v(a+\cdot)-\sigma_aw\|_{H^1(B_{2L})}
 &+\|v\|_{H^1(\mathbb R^3\setminus\bigcup_a B(a,2L))}\Big)
 =o(1)<\eta_0.
 \end{aligned}
\]

Let us define $Q_m=\prod_{j=1}^n[\underline x_j,\overline x_j]$.
Let $\pi$ denote the projection onto the first factor of $\mathbb R^n\times\mathcal H$,
equipped with the Hilbert product norm. For
$\Psi\in C(Q_m,\mathbb R^n\times\mathcal H)$, set
\[
 S_\Psi=\{x\in Q_m:\pi\Psi(x)\in\operatorname{int}Q_m\}.
\]
Let $\mathcal A$ consist of the maps $\Psi$ such that $\Psi(S_\Psi)\subset N_m$ and
\begin{equation}\label{eq:4.6}
\begin{aligned}
x_j=\underline x_j&\ \Longrightarrow\ (\pi\Psi(x))_j\le\underline x_j,\\
x_j=\overline x_j&\ \Longrightarrow\ (\pi\Psi(x))_j\ge\overline x_j,
\end{aligned}
\end{equation}
for $j=1,\ldots,n$.

\begin{lemma}\label{lem:minimax}
For every sufficiently large $m$, 
\[
c_m=\inf_{\Psi\in\mathcal A}F(\Psi),
\qquad
F(\Psi)=\sup_{x\in S_\Psi}\widehat E(\Psi(x)),
\]
is a critical value of $\widehat E$, attained in $N_m$.
\end{lemma}

\begin{proof}
The map $x\mapsto(x,v^0(x))$ belongs to $\mathcal A$. For $\Psi\in\mathcal A$
and $a\in\operatorname{int}Q_m$, by Brouwer's theorem, we have that
$x=P_{Q_m}(x+a-\pi\Psi(x))$, where $P_{Q_m}$ denotes the metric projection.
By \eqref{eq:4.6}, a boundary coordinate would imply
\[
 \begin{aligned}
 x_j=\underline x_j&\ \Longrightarrow\
 a_j\le(\pi\Psi(x))_j\le\underline x_j<a_j,\\
 x_j=\overline x_j&\ \Longrightarrow\
 a_j\ge(\pi\Psi(x))_j\ge\overline x_j>a_j .
 \end{aligned}
\]
Hence $x\in\operatorname{int}Q_m$ and $\pi\Psi(x)=a$. In particular,
\[
 S_\Psi\ne\varnothing,\qquad
 Mc-CMe^{-bL}\le\inf_{N_m}\widehat E\le c_m\le F(\Psi)\le H_m .
\]
If $\Psi_i\in\mathcal A$ and $\Psi_i\to\Psi$ uniformly, then
\eqref{eq:4.6} persists and every $x\in S_\Psi$ belongs to $S_{\Psi_i}$
for all sufficiently large $i$. Hence
\[
 \Psi(x)=\lim_i\Psi_i(x)\in N_m,\qquad
 \widehat E(\Psi(x))=\lim_i\widehat E(\Psi_i(x))\le\liminf_i F(\Psi_i).
\]
Thus $\mathcal A$ is complete and $F$ is lower semicontinuous.
By Ekeland's principle \cite{Ekeland}, for each $\vartheta>0$ there exists
$\Psi\in\mathcal A$ such that
\[
 c_m\le F(\Psi)\le c_m+\vartheta,\qquad
 F(\Phi)\ge F(\Psi)-\vartheta\|\Phi-\Psi\|_\infty
                 \quad(\Phi\in\mathcal A).
\]

Put $K=\overline{S_\Psi}$. Then $\Psi(K)\subset N_m$ and
\[
 F(\Psi)=\max_{x\in K}\widehat E(\Psi(x)),\qquad
 K_0=\{x\in K:\widehat E(\Psi(x))=F(\Psi)\}\ne\varnothing.
\]
We claim that there exists $y_\vartheta\in\Psi(K_0)$ such that
\begin{equation}\label{eq:4.7}
D\widehat E(y_\vartheta)Z\ge-\vartheta
\end{equation}
for all $Z=(\xi,w)$ with
\[
\|Z\|\le1,\qquad
\xi_j\le0\ \text{if }(\pi y_\vartheta)_j=\underline x_j,\qquad
\xi_j\ge0\ \text{if }(\pi y_\vartheta)_j=\overline x_j .
\]

Otherwise, for every $a\in K_0$ we choose an admissible $Z_a$ such that
$D\widehat E(\Psi(a))Z_a<-\vartheta$. By continuity there is a relative
neighborhood $U_a$ of $a$ in $Q_m$ such that
\[
 \begin{aligned}
 D\widehat E(\Psi(x))Z_a&<-\vartheta &&(x\in U_a\cap K),\\
 (\pi\Psi(x))_j\le\underline x_j
 &\ \Longrightarrow\ (\pi\Psi(a))_j=\underline x_j
 \ \Longrightarrow\ (\pi Z_a)_j\le0 &&(x\in U_a),\\
 (\pi\Psi(x))_j\ge\overline x_j
 &\ \Longrightarrow\ (\pi\Psi(a))_j=\overline x_j
 \ \Longrightarrow\ (\pi Z_a)_j\ge0 &&(x\in U_a).
 \end{aligned}
\]
Indeed, each strict inequality at $a$ relative to a face persists in a neighborhood.
Let $\chi_0,\ldots,\chi_l$ be a partition of unity subordinate to the finite
cover $Q_m\setminus K_0,U_{a_1},\ldots,U_{a_l}$, and set
\[
 W(x)=\sum_{i=1}^l\chi_i(x)Z_{a_i},\qquad
 \|W\|_\infty\le1,\qquad \Psi_t=\Psi+tW .
\]
Since $\chi_0=0$ on $K_0$, then
\[
 D\widehat E(\Psi(x))W(x)
 =\sum_{i=1}^l\chi_i(x)D\widehat E(\Psi(x))Z_{a_i}<-\vartheta
 \qquad(x\in K_0).
\]
For $t>0$, the two implications give
\[
 \begin{aligned}
 (\pi\Psi(x))_j\le\underline x_j
 &\ \Longrightarrow\ (\pi\Psi_t(x))_j\le(\pi\Psi(x))_j,\\
 (\pi\Psi(x))_j\ge\overline x_j
 &\ \Longrightarrow\ (\pi\Psi_t(x))_j\ge(\pi\Psi(x))_j .
 \end{aligned}
\]
Thus $\Psi_t$ satisfies \eqref{eq:4.6} and $S_{\Psi_t}\subset S_\Psi$.

By Lemma~\ref{lem:scale-max}, $\widehat E$ is of class $C^1$ on a neighborhood of
$\Psi(K)$. For small $t>0$, choose $x_t\in K$ such that
$\widehat E(\Psi_t(x_t))=\max_K(\widehat E\circ\Psi_t)$.
Since $\widehat E\circ\Psi_t\to\widehat E\circ\Psi$ uniformly on $K$,
every limit point of $x_t$ belongs to $K_0$. Consequently,
\[
 \begin{aligned}
 \frac{\max_K(\widehat E\circ\Psi_t)-F(\Psi)}{t}
 &\le\frac{\widehat E(\Psi_t(x_t))-\widehat E(\Psi(x_t))}{t}\\
 &=\int_0^1 D\widehat E\big(\Psi(x_t)+rtW(x_t)\big)W(x_t)\,dr ,\\
 \limsup_{t\downarrow0}\frac{\max_K(\widehat E\circ\Psi_t)-F(\Psi)}{t}
 &\le\max_{x\in K_0}D\widehat E(\Psi(x))W(x)<-\vartheta .
 \end{aligned}
\]
The strict bounds \eqref{eq:3.5}--\eqref{eq:3.6} on $\Psi(K)$ persist for
sufficiently small $t$. Since $S_{\Psi_t}\subset K$ and $\max_K(\widehat E\circ\Psi_t)<H_m$,
we have $\Psi_t\in\mathcal A$. Hence
\[
 F(\Psi)-\vartheta t\le F(\Psi)-\vartheta\|\Psi_t-\Psi\|_\infty
 \le F(\Psi_t)\le\max_K(\widehat E\circ\Psi_t)<F(\Psi)-\vartheta t,
\]
a contradiction. This proves \eqref{eq:4.7}.

Fix $(k,m)$ and let $\vartheta\downarrow0$. In \eqref{eq:4.7} taking $Z=(0,\pm w)$,
$\|w\|_{\mathcal H}\le1$, gives
\[
 \|\widehat E_v(y_\vartheta)\|_{\mathcal H^*}\le\vartheta,\qquad
 c_m\le\widehat E(y_\vartheta)=F(\Psi)\le c_m+\vartheta .
\]
By Lemma~\ref{lem:fixed-compactness}, passing to a subsequence, we may assume that
\[
 y_\vartheta\to y\in N_m,\qquad
 \widehat E(y)=c_m,\qquad \widehat E_v(y)=0 .
\]
Every face containing $\pi y_\vartheta$ also contains $\pi y$ for all sufficiently small
$\vartheta$ along this subsequence, since there are only finitely many closed faces.
Hence, for every unit direction $Z$ admissible at $y$,
\[
 D\widehat E(y)Z=\lim_{\vartheta\downarrow0}D\widehat E(y_\vartheta)Z\ge0 .
\]
If $x=\pi y\in\partial Q_m$, we apply Proposition~\ref{prop:force-derivative} with
$\varepsilon_m=H_m-Mc$ and then Proposition~\ref{prop:descent}(1).
For some $\xi\ne0$, $Z=(\xi,0)/|\xi|$ is allowed and
\[
 0\le D\widehat E(y)\frac{(\xi,0)}{|\xi|}=\frac{D_x(\xi)}{|\xi|}<0.
\]
Hence $\pi y\in\operatorname{int}Q_m$, and testing with both $Z$ and $-Z$
gives $D\widehat E(y)=0$.
\end{proof}

\begin{proof}[Proof of Theorem~\ref{thm:1.1}]
Let $(k,m)$ satisfy \eqref{eq:2.1}. By Lemma~\ref{lem:minimax} and
Proposition~\ref{prop:force-derivative}, for all sufficiently large $m$ there exists $U=u_{k,m}$ such that
\[
 p_a=m_a=0,\qquad -\Delta U=g(U),\qquad J(U)=\widehat E(x,v)=c_m .
\]
By Section~\ref{sec:truncation}, $g(U)=g_{\rm orig}(U)$ and
$G(U)=G_{\rm orig}(U)$. Since
\[
 Mc-CMe^{-bL}\le c_m\le H_m\le Mc+CMe^{-bL},\qquad
 Me^{-bL}\le Cm^{2-bL_0}=o(1),
\]
we obtain that
\begin{equation}\label{eq:4.8}
G(U)\in L^1(\mathbb R^3),\qquad
J(U)=c_m=ck(m+2)+O(Me^{-bL})=ck(m+2)+o(1).
\end{equation}

Fix $R_-$ such that \eqref{eq:3.3} holds for $r\ge R_-$.
By compactness and uniform decay, we may choose $\theta>0$ and $R_+>R_-$,
independently of $(k,m)$, such that
\[
 \max_{w\in\mathcal K}w(R_+)<\theta/2,\qquad
 \min_{w\in\mathcal K}w(R_-)>2\theta .
\]
By \eqref{eq:3.3} and Lemma~\ref{lem:exterior-asymptotics}, there hold uniformly with respect to
$a$ and $\omega\in\mathbb S^2$,
\[
 \begin{aligned}
 \sigma_aU(a+r\omega)&\ge\min_{w\in\mathcal K}w(R_-)-o(1)>\theta
                        &&(0\le r\le R_-),\\
 \sigma_aU(a+r\omega)&\ge\min_{w\in\mathcal K}w(R_+)-o(1)>0
                        &&(R_-\le r\le R_+),\\
 \partial_r(\sigma_aU(a+r\omega))&\le
 -\sqrt\mu\min_{w\in\mathcal K}w(R_+)+o(1)<0
                        &&(R_-\le r\le R_+),\\
 |U(y)|&\le\max_{w\in\mathcal K}w(R_+)+o(1)<\theta
                        &&(\min_a|y-a|\ge R_+).
 \end{aligned}
\]
Since $d>2R_+$, for each $\omega$ there is a unique $r_a(\omega)\in(R_-,R_+)$
such that $\sigma_aU(a+r_a(\omega)\omega)=\theta$. Hence
\[
 \begin{aligned}
 B(a,R_+)\cap\{\sigma_aU>\theta\}
 &=\{a+r\omega:\omega\in\mathbb S^2,\ 0\le r<r_a(\omega)\},\\
 B(a,R_+)\cap\{-\sigma_aU>\theta\}&=\varnothing .
 \end{aligned}
\]
The first set is star-shaped about $a$. By \eqref{eq:2.10}, the numbers of
components of $\{U>\theta\}$ and $\{U<-\theta\}$ are
\begin{equation}\label{eq:4.9}
k(m+1)\quad\text{and}\quad k,
\end{equation}
respectively. Thus $U$ changes sign. The unordered pair of these counts is invariant under
isometries and changes of sign: its smaller entry gives $k$, and the ratio of the larger entry to the smaller one gives $m+1$.

In order to identify the isometries preserving $U$, put $\Pi=\{x_3=0\}$ and
\[
 C_\ell=\{U<-\theta\}\cap B(Q_\ell^-,R_+),\qquad
 b_\ell=\frac1{|C_\ell|}\int_{C_\ell}y\,dy\qquad(0\le\ell<k).
\]
The barycenter of $TC_\ell$ is $Tb_\ell$ for every Euclidean isometry $T$.
By \eqref{eq:2.10} and $\Gamma_k$-invariance, we have
\[
 \begin{aligned}
 \sigma_3 C_0=R\sigma_2 C_0=C_0
 &\ \Longrightarrow\ b_0\in\Pi\cap\operatorname{Fix}(R\sigma_2)
                     =\mathbb R e_\alpha,\\
 C_\ell=R^\ell C_0&\ \Longrightarrow\ b_\ell=R^\ell b_0,\\
 |b_0|&\ge\rho-R_+
 =\left(\frac{2q\gamma}{s}+\tau\right)d-R_+\longrightarrow\infty.
 \end{aligned}
\]
Any isometry $T$ preserving $U$ permutes the sets $C_\ell$, and hence the vertices
$b_\ell$ of a regular $k$-gon. Moreover, it fixes their mean $0$ and preserves
their span $\Pi$. Therefore
\[
 Te_3=\pm e_3,\qquad
 T|_\Pi\in\{R_{2j\alpha},R_{2j\alpha}S:0\le j<k\}.
\]
Thus $\operatorname{Isom}(U)=\Gamma_k$ is finite, which excludes radial symmetry
about any point.

Finally, for each large $k$, the interval in \eqref{eq:2.1} for $m$ has
length $\varepsilon^2/s\to\infty$. We choose a subsequence along which $k(m+2)$
is strictly increasing. By \eqref{eq:4.8}, after omitting finitely many terms, we conclude that
\[
 J(u_j)\longrightarrow\infty,\qquad
 J(u_{j+1})-J(u_j)\ge c-o(1)>0,\qquad J(u_j)>0 .\qedhere
\]
\end{proof}

\subsection{Proof of Theorem~\ref{thm:1.2}}
\label{sec:thm12}

\begin{proof}
Recall that $n=m+2$. Since $(x,y)\mapsto(xy,y/x)$ maps the positive quadrant
onto itself, we may fix a closed axis-parallel rectangle $\mathcal R$ of positive area in
\[
 \left\{(x,y)\in(0,\infty)^2:
 1<cxy<2,\qquad 1-3\varepsilon^2<\frac{2\pi y}{x}<1-2\varepsilon^2\right\}.
\]
For a fixed integer $D\ge1$ and $\mathcal R=[x_1,x_2]\times[y_1,y_2]$, direct computation gives
\[
 \begin{aligned}
 \#\big(\sqrt T\,\mathcal R\cap(D\mathbb Z)^2\big)
 &=\left(\frac{\sqrt T(x_2-x_1)}{D}+O(1)\right)
   \left(\frac{\sqrt T(y_2-y_1)}{D}+O(1)\right)\\
 &=\frac{|\mathcal R|}{D^2}T+O(\sqrt T).
 \end{aligned}
\]
For all integer pairs $(k,n)\in\sqrt T\,\mathcal R$, we have $k,n\asymp\sqrt T$,
and for some fixed $\eta>0$,
\[
 \begin{aligned}
 1+\eta\le\frac{ckn}T&\le 2-\eta,\qquad
 1-3\varepsilon^2+\eta\le\frac{2\pi n}k\le1-2\varepsilon^2-\eta,\\
 sm=2(n-2)\sin\frac\pi k
 &=\frac{2\pi n}k-\frac{4\pi}k+O(n/k^3)
 =\frac{2\pi n}k+O(T^{-1/2}).
 \end{aligned}
\]
Hence \eqref{eq:2.1} holds for sufficiently large $T$. By \eqref{eq:4.8}, we have
\[
 (1+\eta)T-o(1)\le J(u_{k,n-2})\le (2-\eta)T+o(1).
\]
Taking $D=1$ and using \eqref{eq:4.9}, we obtain at least $CT$ geometrically
distinct solutions with energy in $[T,2T]$.

To prove the second assertion, fix $p>0$ and $h\in\mathbb N$ with $h\ge1$. Choose
$bL_0>2+2p$, then $\varepsilon$ as in Section~\ref{sec:variational} and
$\mathcal R,\eta$ as above. For $(x,y)\in\mathcal R$ and $t>0$, it is easy to check that
\[
 c(tx)(y/t)=cxy,\qquad
 \left|\frac{2\pi(y/t)}{tx}-\frac{2\pi y}{x}\right|
 =\frac{2\pi y}{x}|t^{-2}-1|.
\]
Choose $h$ distinct positive rationals $t$ sufficiently close to $1$ so that the
last expression is less than $\eta/2$ on $\mathcal R$. Let $D$ be a common
multiple of their numerators and denominators. There are at least
$C_{p,h}T$ pairs $(k,n)\in\sqrt T\,\mathcal R\cap(D\mathbb Z)^2$.
For each such pair and each chosen $t$, we have
\[
 \begin{aligned}
 (k',n')&=(tk,n/t)\in\mathbb N^2,\qquad k'n'=kn,\qquad k',n'\asymp\sqrt T,\\
 2(n'-2)\sin\frac{\pi}{k'}
 &=\frac{2\pi n}{t^2k}+O(T^{-1/2})
 \in[1-3\varepsilon^2,1-2\varepsilon^2].
 \end{aligned}
\]
With $m'=n'-2$, it follows from \eqref{eq:4.8} that
\[
 \begin{aligned}
 |J(u_{k',m'})-ckn|
 &\le Ck'n'(m')^{-bL_0}
 \le CT^{1-bL_0/2}=o(T^{-p}) .
 \end{aligned}
\]
Since $k'=tk$ takes $h$ distinct values, \eqref{eq:4.9} yields $h$ distinct
classes with energies in
\[
 \left[ckn-\tfrac12T^{-p},\,ckn+\tfrac12T^{-p}\right]\subset[T,2T].
\]
For distinct integer products $q$ and $q'$, the intervals are disjoint, since
$|cq-cq'|\ge c>T^{-p}$.

It remains to count distinct products. Let $r_q$ count the original pairs
$(k,n)\in\sqrt T\,\mathcal R\cap(D\mathbb Z)^2$ with $kn=q$.
Then $\sum_qr_q\ge C_{p,h}T$ and $k,n\le B=C\sqrt T$.
For two such pairs with $kn=k'n'$, put $r=\gcd(k,k')$, $k=ru$ and $k'=rv$.
Then
\[
 \begin{aligned}
 un=vn',\quad\gcd(u,v)=1
 &\ \Longrightarrow\ n=r'v,\quad n'=r'u,\quad r'\in\mathbb N,\\
 j=\max(u,v)&\ \Longrightarrow\ rj=\max(k,k')\le B,\quad
 r'j=\max(n,n')\le B .
 \end{aligned}
\]
Counting the ordered pairs $((ru,r'v),(rv,r'u))$ and applying the Cauchy--Schwarz inequality, we obtain
\[
 \begin{aligned}
 \sum_q r_q^2
 &\le\sum_{j\le B}\big(j^2-(j-1)^2\big)
                 \left\lfloor\frac Bj\right\rfloor^2
 \le 2B^2\sum_{j\le B}\frac1j\le CT\log T,\\
 \#\{q:r_q>0\}
 &\ge\frac{(\sum_qr_q)^2}{\sum_qr_q^2}
 \ge C'_{p,h}\frac{T}{\log T}.
 \end{aligned}
\]
This completes the proof.
\end{proof}

\appendix

\section{Exterior estimates and transmission of stress}
\label{app:A}

\qquad First we estimate the flux through a common face, as required in
Proposition~\ref{prop:descent}. Throughout both appendices, $c$ and $C$ denote positive comparison
constants. Put $f=-g$ and $V=-G$, and denote by $r_{\rm init}$ the threshold in \eqref{eq:3.1}.
By Lemma~\ref{lem:groundstates}, we may first choose $R^*$ large and then decrease $r_*$ so that
\eqref{eq:3.3} holds for $r\ge R^*$ and
\[
 0<r_*\le\inf_{w\in\mathcal K}w(R^*)\le
 \sup_{w\in\mathcal K}w(R^*)\le r_{\rm init}.
\]
In particular,
\begin{equation}\label{eq:A.1}
0<\mu\le\frac{f(t)}t\le\Lambda\qquad(0<|t|\le r_*),
\end{equation}
and the same bounds hold at $t=w(r)$ for $r\ge R^*$. Fix $R_b>R^*$ such that
$2\sup_{w\in\mathcal K}w(R_b)<r_*$. For a fixed $w\in\mathcal K$, let us define
\begin{equation}\label{eq:A.2}
H(\ell)=\ell w(\ell/2)^2 .
\end{equation}
For $\ell\ge2R^*$ and $v\ge0$, there holds
\begin{equation}\label{eq:A.3}
\frac{\ell}{\ell+v}e^{-\sqrt\Lambda v}
\le\frac{H(\ell+v)}{H(\ell)}
\le\frac{\ell}{\ell+v}e^{-\sqrt\mu v}.
\end{equation}
Indeed, for $W(r)=rw(r)$, \eqref{eq:3.3} yields
\[
 \log\frac{(\ell+v)H(\ell+v)}{\ell H(\ell)}
 =2\int_{\ell/2}^{(\ell+v)/2}\frac{W'(r)}{W(r)}\,dr
 \in[-\sqrt\Lambda\,v,-\sqrt\mu\,v].
\]

\begin{proposition}\label{prop:A.1}
Let $d\to\infty$, let $(x_i)$ be a nonempty finite family in $\mathbb R^3$
with mutual distances at least $d$, and let $\sigma_i\in\{-1,1\}$.
Suppose that $u$ is a continuous, decaying weak solution of $\Delta u=f(u)$
outside $\bigcup_i B(x_i,R_b)$ such that
\[
|u|\le r_*,\qquad
u=\sigma_iw_i(R_b)(1+o(1))\ \text{on}\ \partial B(x_i,R_b),\quad w_i\in\mathcal K,
\]
uniformly on the boundary spheres. For $i\ne j$ with
$\ell=|x_j-x_i|\le1.05d$, put $n=(x_j-x_i)/\ell$ and let $D_{ij}$ be the disk
of Lemma~\ref{lem:voronoi-disks}. Then, uniformly with respect to the configuration,
\begin{enumerate}[label=$(\arabic*)$]
\item If $\sigma_i\sigma_j=1$, then
\[
-CH(\ell)\le\int_{D_{ij}}n\cdot T(u)n\,dS\le-cH(\ell).
\]
\item If $\sigma_i\sigma_j=-1$, then
\[
\int_{D_{ij}}T(u)n\,dS=F_{ij}n+o(H(\ell)),\qquad
F_{ij}:=\int_{D_{ij}} n\cdot T(u)n\,dS\asymp H(\ell),
\]
and
\[
\int_{D_{ij}}
|T(u)n-(n\cdot T(u)n)n|\,dS=o(H(\ell)).
\]
\item For every Voronoi cell $V_i$, with the union over the disks on its boundary,
\[
 \int_{\partial V_i\setminus\bigcup_j D_{ij}} |T(u)|\,dS
 \le Ce^{-0.02\sqrt\mu d}H(d).
\]
\end{enumerate}
The constants depend only on the slope bounds, $\mathcal K$, $R^*$ and $R_b$.
\end{proposition}

\subsection{Comparison with the three-dimensional screened potential}
\label{sec:A.1}

\qquad Put $r_j=|x-x_j|$. By \eqref{eq:3.3}, each $w_i\in\mathcal K$ has
an inverse on $(0,w_i(R^*)]$ with values in $[R^*,\infty)$. Fix
\[
 a=\frac{\mu}{2(\sqrt\Lambda+1/R^*)},\quad
 \Gamma(r)=\frac{e^{-ar}}r,\quad p(r)=-\frac{\Gamma'(r)}{\Gamma(r)}
 =a+\frac1r .
\]
Then $p'(r)=-r^{-2}$ and $\Gamma''+2\Gamma'/r=a^2\Gamma$.

\begin{lemma}\label{lem:packing}
If $|x_i-x_j|\ge d\ge1$ for $i\ne j$ and $0<R\le r_j$ for every $j$, then
\[
 \sum_j\Gamma(r_j)\le C(1+R/d)^3\Gamma(R).
\]
\end{lemma}

\begin{proof}
The disjoint balls $B(x_j,d/2)$ with $r_j\le t$ are contained in $B(x,t+d/2)$.
Thus $N(t):=\#\{j:r_j\le t\}\le(1+2t/d)^3$, and
\[
 \sum_j\Gamma(r_j)
 \le\sum_{n\ge0}N(R+(n+1)d)\Gamma(R+nd)
 \le C(1+R/d)^3\Gamma(R)\sum_{n\ge0}(1+n)^3e^{-an}.
\]
\end{proof}

In the exterior domain, put $b(x)=f(u(x))/u(x)$ if $u(x)\ne0$, and
$b(x)=\mu$ otherwise. By \eqref{eq:A.1} and the maximum principle, we have
\[
 \Delta u=b(x)u,\quad \mu\le b(x)\le\Lambda,\qquad
 \|u\|_\infty\le\max_j\max_{\partial B(x_j,R_b)}|u|
 \le(1+o(1))\sup_{w\in\mathcal K}w(R_b)<r_* .
\]

\textbf{Step 1. The change of variable.}
For $v=\pm u$ we have $\Delta v=f(v)$, by oddness. Put
\[
 R=w_i^{-1}(v),\qquad Q=Q_i(v)=\Gamma(R)\quad(v>0),\qquad Q_i(0)=0 .
\]
Since $w_i''+2w_i'/R=f(w_i)$, on $\{v>0\}$ there holds
\[
\begin{aligned}
 f(v)&=w_i''(R)|\nabla R|^2+w_i'(R)\Delta R,\qquad
 A(R)=\frac{f(w_i(R))}{-w_i'(R)},\\
 \Delta R&=-A(R)(1-|\nabla R|^2)+\frac2R|\nabla R|^2 .
\end{aligned}
\]
Hence, $\nabla Q=-p(R)Q\nabla R$ and
\begin{equation}\label{eq:A.4}
\begin{aligned}
 \frac{\Delta Q}{Q}
 &=\left(a^2+\frac{2p(R)}R\right)|\nabla R|^2-p(R)\Delta R\\
 &=a^2+\bigl(p(R)A(R)-a^2\bigr)\bigl(1-|\nabla R|^2\bigr).
\end{aligned}
\end{equation}
By \eqref{eq:3.3} and \eqref{eq:A.1}, we infer that
\[
 A(R)=\frac{f(w_i(R))/w_i(R)}{-w_i'(R)/w_i(R)}
 \ge\frac{\mu}{\sqrt\Lambda+1/R^*}>a,\qquad p(R)A(R)>a^2.
\]
Interior estimates give $v\in W^{2,q}_{\rm loc}$ for every $1<q<\infty$.
The right-hand side of \eqref{eq:A.4} is continuous on $\{v>0\}$, so
strict Laplacian inequalities there imply the corresponding mean value
inequalities.

\textbf{Step 2. Upper comparison.}
Let $\Gamma_j=\Gamma(r_j)$ and $S=\sum_j\lambda_j\Gamma_j$
over an arbitrary subfamily, with $\lambda_j\ge1$. We denote $t^\pm=\max\{\pm t,0\}$.
Suppose that $Q_i(v^+)\le S$ on
the boundary spheres. At a positive maximum of $Q_i(v^+)-S$, which is necessarily
interior by decay, $Q>S\ge\Gamma_j$ for each term. Hence
\[
\begin{aligned}
 R<r_j&\quad\Longrightarrow\quad p(r_j)<p(R),\\
 p(R)Q|\nabla R|&=|\nabla S|\le\sum_j\lambda_jp(r_j)\Gamma_j
 \le p(R)S<p(R)Q .
\end{aligned}
\]
By \eqref{eq:A.4}, we have
\[
 \Delta(Q-S)=a^2(Q-S)+Q(p(R)A(R)-a^2)(1-|\nabla R|^2)>0,
\]
a contradiction. Hence $Q_i(v^+)\le S$ throughout the exterior.

For a single ball, take $K_0=\Gamma(R^*)/\Gamma(R_b)$. Since
$Q_i(w_j(R_b))\le K_0\Gamma(R_b)$, comparison gives
$\Gamma(R)\le K_0\Gamma(r)$ for $R=w_i^{-1}(w_j(r))$, $r\ge R_b$. Thus
\[
 \begin{aligned}
 a(r-R)^+&\le\left(\log\frac{\Gamma(R)}{\Gamma(r)}\right)^+\le\log K_0,\\
 \log\frac{w_j(r)}{w_i(r)}
 &=\int_R^r\frac{-w_i'(s)}{w_i(s)}\,ds
 \le\frac{\sqrt\Lambda+1/R^*}{a}\log K_0 .
 \end{aligned}
\]
Interchanging $i$ and $j$ yields $w_j(r)\asymp w_i(r)$ uniformly for $r\ge R_b$.

On $\partial B(x_i,R_b)$, we have that $\sigma_i u>0$ for large $d$ and
\[
\begin{aligned}
 \sqrt\mu\,|w_i^{-1}(\sigma_i u)-R_b|
 &\le\left|\log\frac{\sigma_i u}{w_i(R_b)}\right|=o(1),\\
 \left|\log\frac{Q_i(\sigma_i u)}{\Gamma(R_b)}\right|
 &\le(a+1/R^*)|w_i^{-1}(\sigma_i u)-R_b|=o(1).
\end{aligned}
\]
Choose $\eta\ge0$ with $\eta=o(1)$ uniformly, such that
$(1-\eta)\Gamma(R_b)\le Q_i(\sigma_i u)\le(1+\eta)\Gamma(R_b)$. On the other boundary spheres, $Q_i(|u|)\le\Gamma(R^*)=K_0\Gamma(R_b)$.
Through applying the comparison to both signs, it leads to
\begin{equation}\label{eq:A.5}
\begin{aligned}
Q_i((\sigma_iu)^+)
&\le(1+\eta)\Gamma_i+K_0\sum_{\substack{j\ne i\\ \sigma_j=\sigma_i}}\Gamma_j,\\
Q_i((\sigma_iu)^-)
&\le K_0\sum_{\sigma_j\ne\sigma_i}\Gamma_j .
\end{aligned}
\end{equation}

\textbf{Step 3. Lower comparison.}
Set $r_c=0.61d$ and
\[
 S_K=(1-\eta)\Gamma_i
       -K\left(\Gamma(r_c)+\sum_{\sigma_j\ne\sigma_i}\Gamma_j\right).
\]
We claim that, for some fixed $K\ge1$, in the annulus $R_b<r_i<r_c$,
\begin{equation}\label{eq:A.6}
S_K>0\quad\Longrightarrow\quad
\sigma_iu>0\quad\text{and}\quad Q_i(\sigma_iu)\ge S_K .
\end{equation}
First suppose that $\sigma_i u>0$ on $\{S_K>0\}$ in this annulus.
Since $S_K\le0$ at $r_i=r_c$ and $S_K\le Q_i(\sigma_i u)$ at $r_i=R_b$,
a positive maximum of $S_K-Q_i((\sigma_i u)^+)$ must be interior. At that point
\[
 0<Q<S_K<\Gamma_i,\qquad
 K\Gamma_j<(1-\eta)\Gamma_i\quad(\sigma_j\ne\sigma_i),
\]
so $R>r_i$, $r_j>r_i$ for $\sigma_j\ne\sigma_i$, and
\[
\begin{aligned}
 p(R)Q|\nabla R|=|\nabla S_K|
 &\ge (1-\eta)p(r_i)\Gamma_i-K\sum_{\sigma_j\ne\sigma_i}p(r_j)\Gamma_j\\
 &\ge p(r_i)(S_K+K\Gamma(r_c))>p(R)Q .
\end{aligned}
\]
By \eqref{eq:A.4}, $\Delta Q<a^2Q<a^2(S_K+K\Gamma(r_c))=\Delta S_K$,
which is impossible at the maximum.

\textbf{Step 4. The sign in the comparison region.}
On $\{R_b\le r_i\le r_c,\ \sigma_i u\le0\}$, if this set is nonempty, let $K$ be
the maximum of
\begin{equation}\label{eq:A.7}
\frac{(1-\eta)\Gamma_i}
{\Gamma(r_c)+\sum_{\sigma_j\ne\sigma_i}\Gamma_j}.
\end{equation}
Suppose that $K\to\infty$ along a sequence, and let $x$ be a maximizing point.
Then $S_K(x)=0$ and $r_i(x)<r_c$. Since $S_K>0$ implies $\sigma_i u>0$,
Step~3 applies for this $K$.

For $R_b\le r_i\le R_b+10$, by \eqref{eq:A.5} and Lemma~\ref{lem:packing}, we have
\[
 Q_i((\sigma_i u)^-)\le C\Gamma(d-R_b-10),\qquad
 \delta:=\sup_{R_b\le r_i\le R_b+10}(\sigma_i u)^-=o(1).
\]
Indeed, wherever the negative part is nonzero, its inverse radius is at
least $d-R_b-10-C$, since $p\ge a$. Comparing
$(-\Delta+\Lambda)(\sigma_i u+\delta)
=(\Lambda-b(x))(\sigma_i u+\delta)+b(x)\delta\ge0$
with the radial solution in the annulus, we have
\[
 \sigma_i u+\delta\ge
 \frac12\inf_{w\in\mathcal K}w(R_b)\,
 \frac{R_b}{r_i}
 \frac{\sinh(\sqrt\Lambda(R_b+10-r_i))}{\sinh(10\sqrt\Lambda)} .
\]
The right-hand side is bounded below by a positive constant for
$r_i\le R_b+5$; hence $r_i(x)>R_b+5$.

Set $x_0=x-(x-x_i)/r_i(x)$. Then $\Gamma_i(x_0)\ge e^a\Gamma_i(x)$.
For $j\ne i$ with $r_j(x)\le0.65d$, direct calculation gives
\[
\begin{aligned}
 2(x-x_i)\cdot(x-x_j)
 &=r_i(x)^2+r_j(x)^2-|x_i-x_j|^2\\
 &\le(0.61^2+0.65^2-1)d^2<0,\\
 r_j(x_0)^2-r_j(x)^2
 &=1-\frac{2(x-x_i)\cdot(x-x_j)}{r_i(x)}>0 .
\end{aligned}
\]
The remaining centers satisfy
\[
 \sum_{r_j(x)>0.65d}\Gamma_j(x_0)
 \le C\Gamma(0.65d-1)=o(\Gamma(r_c)).
\]
Since $K\Gamma(r_c)\le(1-\eta)\Gamma_i(x)$, then
\[
\begin{aligned}
 S_K(x_0)
 &\ge S_K(x)+(1-\eta)(e^a-1)\Gamma_i(x)-K o(\Gamma(r_c))\\
 &\ge c\Gamma_i(x).
\end{aligned}
\]
By Step~3, $Q_i(\sigma_i u(x_0))\ge S_K(x_0)\ge c\Gamma_i(x)$. Hence
\[
 w_i^{-1}(\sigma_i u(x_0))\le r_i(x)+C,\qquad
 \sigma_i u(x_0)\ge w_i(r_i(x)+C)\ge c_1 w_i(r_i(x)).
\]

For $j\ne i$, we have $r_j(x)\ge d-r_i(x)\ge0.39d$, so $B(x,3)$ lies in the
exterior and $\sup_{B(x,3)}\Gamma_j\le C\Gamma_j(x)$. By
\eqref{eq:A.5} and \eqref{eq:A.7}, we have
\[
 \sup_{B(x,3)} Q_i((\sigma_i u)^-)
 \le C\sum_{\sigma_j\ne\sigma_i}\Gamma_j(x)
 \le C\Gamma_i(x)/K,
\]
where $(\sigma_i u)^->0$. Let $R=w_i^{-1}((\sigma_i u)^-)$, then
\[
\begin{aligned}
 \log(K/C)&\le\log\frac{\Gamma_i(x)}{\Gamma(R)}
 =\int_{r_i(x)}^R p(s)\,ds\le (a+1/R^*)(R-r_i(x)),\\
 \frac{w_i(R)}{w_i(r_i(x))}
 &\le e^{-\sqrt\mu(R-r_i(x))}
 \le CK^{-\sqrt\mu/(a+1/R^*)}.
\end{aligned}
\]
Put $\delta_K=CK^{-\sqrt\mu/(a+1/R^*)}w_i(r_i(x))$. On $B(x,3)$, there holds
\[
 v:=\sigma_i u+\delta_K\ge0,\qquad
 (-\Delta+b)v=b\delta_K,\qquad v(x)\le\delta_K .
\]
The interior Harnack inequality gives
\[
 \begin{aligned}
 c_1 w_i(r_i(x))&\le v(x_0)\le\sup_{B(x,3/2)}v\\
 &\le C\bigl(v(x)+\|b\delta_K\|_{L^\infty(B(x,3))}\bigr)
 \le C\delta_K=o(w_i(r_i(x))),
 \end{aligned}
\]
a contradiction. Taking $K$ larger than the uniform bound in \eqref{eq:A.7}
proves \eqref{eq:A.6}.

For $R_b<r_i<r_c$, let
\[
 \theta_i=\eta+\frac{\Gamma(r_c)+\sum_{j\ne i}\Gamma_j}{\Gamma_i}.
\]
If $\theta_i$ is sufficiently small, then \eqref{eq:A.5}--\eqref{eq:A.6} give
$\sigma_i u>0$ and, with $R=w_i^{-1}(\sigma_i u)$,
\[
 \left|\frac{\Gamma(R)}{\Gamma_i}-1\right|\le C\theta_i,\qquad
 a|R-r_i|\le\left|\log\frac{\Gamma(R)}{\Gamma_i}\right|\le C\theta_i .
\]
Using \eqref{eq:3.3} together with
$|\log(w_i(R)/w_i(r_i))|\le(\sqrt\Lambda+1/R^*)|R-r_i|$, we obtain
\begin{equation}\label{eq:A.8}
\left|\frac{\sigma_iu}{w_i(r_i)}-1\right|
\le C\left(\eta+\frac{\Gamma(r_c)+\sum_{j\ne i}\Gamma_j}{\Gamma_i}\right),
\end{equation}
with constants independent of $i$ and of the configuration.

\subsection{Estimates away from the midpoint}
\label{sec:A.2}

\qquad Let $R=\min_jr_j>R_b$. By \eqref{eq:A.5} and
Lemma~\ref{lem:packing}, for $u(x)\ne0$ and $\widetilde R=w_i^{-1}(|u(x)|)$, we deduce that
\[
\begin{aligned}
 \Gamma(\widetilde R)&\le C\sum_j\Gamma_j\le C(1+R/d)^3\Gamma(R),\\
 a(R-\widetilde R)^+
 &\le\left(\log\frac{\Gamma(\widetilde R)}{\Gamma(R)}\right)^+
 \le C\log(2+R/d).
\end{aligned}
\]
By the single-ball comparison, $|u(x)|\le C(2+R/d)^Cw(R)$.
For $R\ge R_b+2$, the distance to the nearest center varies by at most one in $B(x,1)$.
Interior estimates and \eqref{eq:3.3} yield
\begin{equation}\label{eq:A.9}
 |u(x)|+|\nabla u(x)|\le C\sup_{B(x,1)}|u|\le C(2+R/d)^Cw(R).
\end{equation}
On the Voronoi boundary, \eqref{eq:A.1} gives $|T(u)|\le C(|\nabla u|^2+u^2)$. On a face at distance $\ell/2$ from $x_i$, let $\rho$
denote the distance to the midpoint in the bisecting plane. Then
\[
 R^2=\ell^2/4+\rho^2,\qquad 2\pi\rho\,d\rho=2\pi R\,dR,\qquad
 \#\{j:|x_i-x_j|\le2R\}\le(1+4R/d)^3 .
\]
Outside the disks, $R\ge0.51d$ by Lemma~\ref{lem:voronoi-disks}.
Writing $\tau=R-0.51d$, we have
\[
 w(R)^2\le w(d/2)^2 e^{-0.02\sqrt\mu d}e^{-2\sqrt\mu\tau},
 \qquad R(2+R/d)^C\le C'd e^{\sqrt\mu\tau}.
\]
Summing the resulting bounds over the faces of a single cell gives
\begin{equation}\label{eq:A.10}
\begin{aligned}
 \int_{\partial V_i\setminus\bigcup_j D_{ij}}|T(u)|\,dS
 &\le C\int_{0.51d}^\infty R(2+R/d)^Cw(R)^2\,dR\\
 &\le Ce^{-0.02\sqrt\mu d}H(d)\int_0^\infty e^{-\sqrt\mu\tau}\,d\tau ,
\end{aligned}
\end{equation}
which proves part~(3) of Proposition~\ref{prop:A.1}.

Put $r=\ell/2$, $x_i=(-r,0)$ and $x_j=(r,0)$ in coordinates
$(z,y)\in\mathbb R\times\mathbb R^2$, so that $n=e_z$. On $D_{ij}$,
\[
 s=\sqrt{r^2+|y|^2}=R\le0.54d,\qquad
 |T(u)(0,y)|\le Cw(s)^2 .
\]
By \eqref{eq:3.3}, we get 
\[
 \left(\frac rs\right)^2e^{-2\sqrt\Lambda(s-r)}
 \le\frac{w(s)^2}{w(r)^2}
 \le\left(\frac rs\right)^2e^{-2\sqrt\mu(s-r)}.
\]
Since $\sqrt{r^2+d^2/64}-r\ge cd$ and $s-r=|y|^2/(s+r)$, then
\[
\begin{aligned}
 \int_{D_{ij}}w(s)^2\,dS
 &=2\pi\int_r^{\sqrt{r^2+d^2/64}}sw(s)^2\,ds
 \asymp rw(r)^2\asymp H(\ell),\\
 \int_{D_{ij}\cap\{|y|\ge d^{3/4}\}}(|T(u)|+w(s)^2)\,dS
 &\le CH(\ell)\int_{c\sqrt d}^\infty e^{-2\sqrt\mu t}\,dt=o(H(\ell)).
\end{aligned}
\]

\subsection{The limiting fields at a contact}
\label{sec:A.3}

\qquad Consider a sequence of pairs as in Proposition~\ref{prop:A.1} with
fixed signs and $|y_k|=o(d)$. Put
\[
 s_k=\sqrt{r^2+|y_k|^2},\qquad \omega_k=w_i(s_k),\qquad
 U_k(z,y)=\frac{u(z,y_k+y)}{\omega_k},\qquad
 V_k(t)=\frac{V(\omega_kt)}{\omega_k^2}.
\]
For bounded $(z,y)$, the distances at $(z,y_k+y)$ satisfy
\[
\begin{aligned}
 \sqrt{(r\pm z)^2+|y_k+y|^2}
 &=s_k+\frac{\pm rz+y_k\cdot y}{s_k}+O(d^{-1})
 =s_k\pm z+o(1),\\
 \min_{h\ne i,j}r_h&\ge0.72d-|z|\ge s_k+cd
\end{aligned}
\]
when other centers are present, by Lemma~\ref{lem:voronoi-disks}. Thus
$R=s_k-|z|+o(1)$, and by \eqref{eq:3.3} and \eqref{eq:A.9}, we have
\[
\begin{aligned}
 |U_k|+|\nabla U_k|
 &\le C\frac{w_i(R)}{w_i(s_k)}\le C e^{C(|z|+o(1))},\\
 \Delta U_k&=f_k(U_k),\qquad
 f_k(t)=V_k'(t)=\frac{f(\omega_kt)}{\omega_k},\qquad
 |f_k(t)|\le\Lambda |t|\quad (|\omega_kt|\le r_*).
\end{aligned}
\]
By interior $W^{2,q}$ estimates for $q>3$ and the local equicontinuity of
$V_k$, up to a subsequence, we may assume that
\[
 U_k\to U\ \text{in }C^1_{\rm loc}(\mathbb R^3),\qquad
 \Delta U_k\overset{*}{\rightharpoonup}\Delta U\ \text{in }L^\infty_{\rm loc},
 \qquad V_k\to V_*\ \text{locally uniformly}.
\]
In particular $\sup_{|z|\le L,\,y\in\mathbb R^2}(|U|+|\nabla U|)\le Ce^{CL}$.
The function $V_*$ is even and satisfies $V_*(0)=0$, and integration of
$\mu t\le f_k(t)\le\Lambda t$ on bounded positive intervals yields that
\begin{equation}\label{eq:A.11}
\frac\mu2(t^2-s^2)\le V_*(t)-V_*(s)\le\frac\Lambda2(t^2-s^2)
\qquad(0\le s\le t).
\end{equation}
Passing to the limit in $|\Delta U_k|\le\Lambda |U_k|$,
$U_k\Delta U_k\ge\mu U_k^2$ and
$\nabla[V_k(U_k)]=\Delta U_k\,\nabla U_k$ in the sense of distributions gives
\[
 |\Delta U|\le\Lambda |U|,\qquad U\Delta U\ge\mu U^2,\qquad
 \nabla[V_*(U)]=\Delta U\,\nabla U .
\]

The single-ball comparison gives $c\le w_j(s_k)/\omega_k\le C$.
For $W=w_i$ or $W=w_j$ and $|t-s_k|\le L$, the radial equation yields
\[
 \frac{W(t)+|W'(t)|+|W''(t)|}{\omega_k}
 \le C\frac{W(t)}{\omega_k}\le C_L .
\]
Thus, along a subsequence, locally in $C^1(\mathbb R)$, there hold
\[
 \frac{w_i(s_k+z)}{\omega_k}\to U_-(z),\qquad
 \frac{w_j(s_k-z)}{\omega_k}\to U_+(z),\qquad
 \frac{w_j(s_k)}{\omega_k}\to b_0\in[c,C].
\]
We claim
\begin{equation}\label{eq:A.12}
\begin{aligned}
U_-'&=-\sqrt{2V_*(U_-)},& U_-(0)&=1,\\
U_+'&=\sqrt{2V_*(U_+)},& U_+(0)&=b_0 .
\end{aligned}
\end{equation}
Indeed, by \eqref{eq:3.3}, we have
\[
\begin{aligned}
 \frac{d}{dt}\left(\frac12W'(t)^2-V(W(t))\right)&=-\frac2tW'(t)^2,\\
 0\le\frac12W'(t)^2-V(W(t))
 &=\int_t^\infty\frac{2W'(s)^2}{s}\,ds\\
 &\le\frac{CW(t)^2}t\int_t^\infty e^{-2\sqrt\mu(s-t)}\,ds .
\end{aligned}
\]
Taking $t=s_k\pm z$, dividing by $\omega_k^2$ and letting $k\to\infty$
yields $\tfrac12(U_\pm')^2=V_*(U_\pm)$. The signs follow from $W'<0$.

For fixed $z<0$ and $y\in\mathbb R^2$, direct calculation gives
\[
\begin{aligned}
 \frac{\Gamma_j}{\Gamma_i}
 &=\frac{r_i}{r_j}e^{-a(r_j-r_i)}\to e^{2az},\\
 \frac{\Gamma(r_c)+\sum_{h\ne i,j}\Gamma_h}{\Gamma_i}
 &\le C\frac{\Gamma(0.61d)+\Gamma(0.70d)}{\Gamma(s_k+z+o(1))}
 \to0,\\
 \left|\log\frac{w_i(r_i)}{w_i(s_k+z)}\right|
 &\le C|r_i-s_k-z|\to0 .
\end{aligned}
\]
Here we have used Lemma~\ref{lem:packing} and $s_k\le0.525d+o(d)$.
For sufficiently negative $z$, \eqref{eq:A.8} now gives
$|\sigma_i U(z,y)/U_-(z)-1|\le Ce^{2az}$, and this bound is independent of
$y$. Interchanging $i$ and $j$ and reversing $z$, we obtain, uniformly with respect to $y\in\mathbb R^2$,
\begin{equation}\label{eq:A.13}
\begin{aligned}
U(z,y)&=\sigma_iU_-(z)\bigl(1+O(e^{-2a|z|})\bigr)&\qquad(z&\to-\infty),\\
U(z,y)&=\sigma_jU_+(z)\bigl(1+O(e^{-2a|z|})\bigr)&\qquad(z&\to+\infty).
\end{aligned}
\end{equation}
\subsection{A common scalar coordinate for both signs}
\label{sec:A.4}

\qquad On any interval where $V_*+b>0$, put
$I_b'(t)=[2(V_*(t)+b)]^{-1/2}$ and $W=I_b(U)$. Since
$\nabla[V_*(U)]=\Delta U\,\nabla U$ in the weak sense, the product rule gives
\begin{equation}\label{eq:A.14}
\begin{aligned}
 \Delta W
 &=\frac{\Delta U}{\sqrt{2(V_*(U)+b)}}
   -\frac{\nabla[V_*(U)]\cdot\nabla U}{[2(V_*(U)+b)]^{3/2}}\\
 &=\frac{\Delta U}{\sqrt{2(V_*(U)+b)}}(1-|\nabla W|^2).
\end{aligned}
\end{equation}

\textbf{Step 1. Comparison on strips.}
In the strip $|z|\le L$, suppose that $\inf(V_*(U)+b)>0$. By
Section~\ref{sec:A.3}, $W$ and $\nabla W$ are bounded. Since
\[
 1-|\nabla W|^2=-(\nabla W\pm e_z)\cdot\nabla(W\mp z),
\]
we obtain
\[
 \Delta(W\mp z)+\mathbf b_\pm\cdot\nabla(W\mp z)=0,\qquad
 \mathbf b_\pm=\frac{\Delta U(\nabla W\pm e_z)}{\sqrt{2(V_*(U)+b)}} .
\]
For $h=\pm(W-z)$ or $h=\pm(W+z)$, write the corresponding operator as
$\mathcal L=\Delta+\mathbf b\cdot\nabla$, with $|\mathbf b|\le B$.
Choose $\kappa>0$ with $\kappa^2-B\kappa>2+B$. Then
\[
 \begin{aligned}
 \phi&=\cosh(\kappa L)-\cosh(\kappa z)+\sqrt{1+|y|^2}\ge1,\\
 \mathcal L\phi
 &\le-\kappa^2\cosh(\kappa z)+2+B(\kappa|\sinh(\kappa z)|+1)<0 .
 \end{aligned}
\]
Since $h-\varepsilon\phi\to-\infty$ uniformly as $|y|\to\infty$,
the maximum principle on finite cylinders yields
$h-\varepsilon\phi\le\sup_{|z|=L}h$. Letting $\varepsilon\downarrow0$ gives
\[
 \inf_{|z|=L}(W\mp z)\le W\mp z\le\sup_{|z|=L}(W\mp z)
 \qquad (|z|\le L).
\]

\textbf{Step 2. Opposite signs.}
Since $T(-u)=T(u)$, we may assume that $\sigma_i=-1$ and $\sigma_j=1$.
Let $b>0$ and $I_b(0)=0$. For $t>0$, set
\[
\begin{aligned}
 L_b(t)
 &=\lim_{R\to\infty}
 \left(I_b(R)-\int_t^R\frac{ds}{\sqrt{2V_*(s)}}\right)\\
 &=I_b(t)+\int_t^\infty
 \left(\frac1{\sqrt{2(V_*(s)+b)}}-\frac1{\sqrt{2V_*(s)}}\right)\,ds .
\end{aligned}
\]
By \eqref{eq:A.11}, the integrand is $O_b(s^{-3})$ at infinity.
From \eqref{eq:A.12}, one has
\[
 \int_1^{U_-(z)}\frac{ds}{\sqrt{2V_*(s)}}=-z,\qquad
 \int_{b_0}^{U_+(z)}\frac{ds}{\sqrt{2V_*(s)}}=z .
\]
In particular, $U_-(z)\to\infty$ as $z\to-\infty$ and
$U_+(z)\to\infty$ as $z\to+\infty$. For $s,t>0$,
\[
 |I_b(s)-I_b(t)|\le\frac1{\sqrt\mu}\left|\log\frac st\right| .
\]
Thus \eqref{eq:A.13} and the oddness of $I_b$ give, uniformly in $y$,
\[
 W(z,y)-z=
 \begin{cases}
 -I_b(U_-(z))-z+o(1)=-L_b(1)+o(1),&z\to-\infty,\\
 I_b(U_+(z))-z+o(1)=L_b(b_0)+o(1),&z\to+\infty .
 \end{cases}
\]

Differentiating under the integral sign, with the majorant $C(1+s)^{-3}$
on compact $b$-intervals in $(0,\infty)$, we get
\[
\begin{aligned}
 \frac1{2b\sqrt\Lambda}
 &=\int_0^\infty\frac{ds}{(\Lambda s^2+2b)^{3/2}}\\
 &\le-\partial_bL_b(t)=\int_0^\infty\frac{ds}{[2(V_*(s)+b)]^{3/2}}
 \le\frac1{2b\sqrt\mu}.
\end{aligned}
\]
Thus $L_b(t)$ decreases from $+\infty$ to $-\infty$ as $b$ ranges over
$(0,\infty)$. Let $b>0$ be the unique solution of $L_b(1)+L_b(b_0)=0$.
For this value of $b$, from Step~1, it follows that 
\[
 |W(z,y)-z-L_b(b_0)|\le
 \sup_{|z|=L}|W-z-L_b(b_0)|\longrightarrow0\quad(L\to\infty).
\]
Hence $\nabla W=e_z$ and $\nabla U=\sqrt{2(V_*(U)+b)}\,e_z$. We denote
\[
 T_*(U)=\nabla U\otimes\nabla U-
             \left(\frac12|\nabla U|^2+V_*(U)\right)I ,
\]
we obtain
\begin{equation}\label{eq:A.15}
 T_*(U)e_z
 =\bigl[2(V_*(U)+b)-(2V_*(U)+b)\bigr]e_z=be_z,\qquad b>0.
\end{equation}

\textbf{Step 3. Equal signs.}
Take $\sigma_i=\sigma_j=1$. For fixed $(z,y)$, all negative centers
have distance at least $s_k+cd$ from $(z,y_k+y)$. By \eqref{eq:A.5},
Lemma~\ref{lem:packing} and the inverse radius estimate of
Section~\ref{sec:A.2}, we obtain
\[
\begin{aligned}
 Q_i(u^-(z,y_k+y))&\le C\Gamma(s_k+cd),\\
 U_k^-(z,y)&\le C\frac{w_i(s_k+cd-C)}{w_i(s_k)}
 \le C e^{-\sqrt\mu(cd-C)}\to0 .
\end{aligned}
\]
Hence $U\ge0$, and by \eqref{eq:A.13}, $U\ge1$ for $|z|\ge L$ provided that $L$ is large.
For $\varepsilon>0$,
\[
 (-\Delta+\Lambda)\left(
 U-\frac{\cosh(\sqrt\Lambda z)}{\cosh(\sqrt\Lambda L)}
 +\varepsilon(4/\Lambda+|y|^2)\right)\ge\varepsilon\Lambda|y|^2 .
\]
Comparison on large cylinders, letting $\varepsilon\downarrow0$, we have
\[
 U(z,y)\ge\frac{\cosh(\sqrt\Lambda z)}{\cosh(\sqrt\Lambda L)}
 \quad(|z|\le L),\qquad m_0:=\inf U>0 .
\]
Fix $0<\beta<V_*(m_0)$ and put
\[
 W=I_{-\beta}(U),\qquad
 I_{-\beta}(t)=\int_{m_0}^t\frac{ds}{\sqrt{2(V_*(s)-\beta)}} .
\]
Since $V_*(U)-\beta\ge(1-\beta/V_*(m_0))V_*(U)$, \eqref{eq:A.11}
and \eqref{eq:A.14} imply
\[
 W\ge0,\qquad
 0\le\frac{\Delta U}{\sqrt{2(V_*(U)-\beta)}}
 \le\frac{\Lambda}{\sqrt{\mu(1-\beta/V_*(m_0))}}=:M_\beta .
\]
As in Step~2, the integrand differs from $(2V_*)^{-1/2}$ by
$O_\beta(t^{-3})$ at infinity. Thus \eqref{eq:A.12}--\eqref{eq:A.13}
yield constants $c_\pm$ such that, uniformly with respect to $y$,
\[
 W(z,y)=\pm z+c_\pm+o(1)\quad(z\to\pm\infty).
\]
By Step~1, $W(z,y)\mp z\ge\inf_{|z|=L}(W\mp z)\to c_\pm$; hence
$W(z,y)\ge\max\{z+c_+,-z+c_-\}$.

\textbf{Step 4. The gradient estimate.}
Following the two-point argument of \cite{AX}, fix $K>M_\beta+1$ and
$0<\varepsilon\le1$, and put
\[
 \rho(t)=t+\frac{\varepsilon}{K}(1-e^{-Kt}),\qquad
 \rho'(t)=1+\varepsilon e^{-Kt},\qquad
 \rho''(t)=-K\varepsilon e^{-Kt}.
\]
Suppose that the supremum of $W(Y)-W(X)-\rho(|Y-X|)$ is positive.
Writing $z_X$ and $z_Y$ for the axial coordinates, we have, as
$z_Y\to\pm\infty$,
\[
 W(Y)-W(X)-\rho(|Y-X|)
 \le\pm(z_Y-z_X)-|Y-X|+o(1)\le o(1).
\]
Thus $|z_Y|\le C$ along a maximizing sequence. Since $W\ge0$ and
$W,\nabla W$ are bounded on strips, a positive excess implies
\[
 |Y-X|\le W(Y)\le C,\qquad |z_X|\le C,\qquad
 0<c\le W(Y)-W(X)\le C|Y-X|.
\]
Translate $W$ and the pair simultaneously in the transverse directions so that
$X$ lies on the axis. By \eqref{eq:A.14}, $|\Delta W|\le M_\beta(1+|\nabla W|^2)$.
Interior estimates yield a subsequential $C^1_{\rm loc}$ limit
$\widetilde W$, attaining the same supremum at the limiting pair $(X,Y)$.
Taking a weak-star limit of the translated coefficients, we obtain
\[
 \Delta\widetilde W=A(1-|\nabla\widetilde W|^2),\qquad 0\le A\le M_\beta .
\]
Put $t=|Y-X|$, $e=(Y-X)/t$ and $s=\varepsilon e^{-Kt}$. Differentiating
at the maximizing pair yields
\[
 \nabla\widetilde W(Y)=\nabla\widetilde W(X)=\rho'(t)e=(1+s)e .
\]
For $S=I-2e\otimes e$ and $|v|<t/4$, we have
\[
 \begin{aligned}
 Y+Sv-(X+v)&=(t-2e\cdot v)e,\qquad u(v)=t-2e\cdot v>0,\\
 \Delta_v[\rho(u(v))]&=4\rho''(u(v))=-4Kse^{2Ke\cdot v}.
 \end{aligned}
\]
The function
$E(v)=\widetilde W(Y+Sv)-\widetilde W(X+v)-\rho(u(v))$
attains a maximum at zero. For fixed $s>0$ and sufficiently small $r$,
both gradients have length greater than one whenever $|v|<r$. By $S^{\mathsf T}S=I$,
for a.e.\ $v$ in this ball, we deduce that
\[
\begin{aligned}
 \Delta E(v)
 &=\Delta\widetilde W(Y+Sv)-\Delta\widetilde W(X+v)+4Kse^{2Ke\cdot v}\\
 &\ge -M_\beta\bigl(|\nabla\widetilde W(Y+Sv)|^2-1\bigr)+4Kse^{-2Kr}\\
 &\ge -M_\beta(2s+s^2+o(1))+4Kse^{-2Kr}\\
 &\ge (4K-3M_\beta)s+o(1)>0\qquad(r\downarrow0).
\end{aligned}
\]
This contradicts the mean value inequality. Letting $\varepsilon\downarrow0$
and interchanging the two points, we obtain
\[
 |W(Y)-W(X)|\le |Y-X|,\qquad
 \frac{|\nabla U|^2}{2(V_*(U)-\beta)}=|\nabla W|^2\le1.
\]
Letting $\beta\uparrow V_*(m_0)$ yields
\begin{equation}\label{eq:A.16}
e_z\cdot T_*(U)e_z
=\frac12|\nabla U|^2-V_*(U)-|\nabla_y U|^2
\le-V_*(m_0)<0 .
\end{equation}

\subsection{Passage back to the disks}
\label{sec:A.5}

\begin{proof}[Completion of the proof of Proposition~\ref{prop:A.1}]
For any $|y_k|\le d^{3/4}=o(d)$, we take a subsequence as in
Section~\ref{sec:A.3}. At the origin of the translated coordinates,
\[
\begin{aligned}
 \frac{T(u)(0,y_k)n}{w_i(s_k)^2}
 &=\left[(\partial_zU_k)\nabla U_k-
 \left(\tfrac12|\nabla U_k|^2+V_k(U_k)\right)e_z\right](0)\\
 &\longrightarrow T_*(U)(0)e_z .
\end{aligned}
\]
By \eqref{eq:A.15}--\eqref{eq:A.16}, each limit has a normal component
of sign $-\sigma_i\sigma_j$ and, for opposite signs, vanishing transverse
component. Since $w_i(s)\asymp w(s)$ uniformly for $|y|\le d^{3/4}$, then
\[
 \begin{aligned}
 cw(s)^2&\le-\sigma_i\sigma_j\,n\cdot T(u)n\le Cw(s)^2,\\
 |T(u)n-(n\cdot T(u)n)n|&=o(1)w(s)^2
                  \qquad(\sigma_i\ne\sigma_j).
 \end{aligned}
\]
Otherwise, a violating sequence would admit a convergent subsequence
contradicting these limits. By Section~\ref{sec:A.2}, we have
\[
 \begin{aligned}
 -\sigma_i\sigma_j\int_{D_{ij}}n\cdot T(u)n\,dS
 &\ge c\int_{|y|\le d^{3/4}}w(s)^2\,dy-o(H(\ell))
 \ge c'H(\ell),\\
 \int_{D_{ij}} |T(u)|\,dS&\le C H(\ell).
 \end{aligned}
\]
For opposite signs we also have
\[
 \int_{D_{ij}}|T(u)n-(n\cdot T(u)n)n|\,dS
 \le o(1)\int_{D_{ij}}w(s)^2\,dS+o(H(\ell))=o(H(\ell)).
\]
This proves parts~(1) and~(2). Part~(3) follows from \eqref{eq:A.10}.
\end{proof}

\section{The position derivative on the boundary}
\label{app:B}

\begin{proof}[Proof of Proposition~\ref{prop:descent}]
For $O\in\Gamma_k$ we have $V_{Oa}=OV_a$ and $\nabla u(Oy)=O\nabla u(y)$.
By \eqref{eq:stress}--\eqref{eq:4.1}, we have
\[
 T(u)(Oy)=OT(u)(y)O^{\mathsf T},\qquad
 F_{Oa}=\int_{\partial V_a}T(u)(Oy)O\nu(y)\,dS_y=OF_a.
\]
The stabilizers in Section~\ref{sec:symmetry} imply
$F_{P_{j,0}}\in\mathbb R e_0$ and $F_{Q_0^-}\in\mathbb R e_\alpha$.
Summing over the $k$ rotations gives
\begin{equation}\label{eq:B.0}
D_x(\xi)
=k\left[
\sum_{j=0}^m(F_{P_{j,0}}\cdot e_0)\dot r_j
+(F_{Q_0^-}\cdot e_\alpha)\dot\rho
\right],
\end{equation}
where $\dot r_0,\ldots,\dot r_m,\dot\rho$ are independent, by \eqref{eq:2.8}
and its inverse. Thus
\[
D_x=0\quad\Longrightarrow\quad
F_{P_{j,0}}\cdot e_0=F_{Q_0^-}\cdot e_\alpha=0\quad(0\le j\le m)
\quad\Longrightarrow\quad F_a=0\quad\text{for all }a .
\]

\textbf{Step 1. Pairing the two sides of a face.}
On $D_{aa'}$ the two outward normals are $n=(a'-a)/|a'-a|$ and $-n$.
Hence the disk contributes to $-D_x(\xi)$ the quantity
\begin{equation}\label{eq:B.1}
\left(\int_{D_{aa'}}T(u)n\,dS\right)\cdot(\dot a'-\dot a).
\end{equation}
First we fix $\tau$. Since $sr_m=2\gamma d$ and $r_i-r_{i-1}=b_i$, we have
\begin{equation}\label{eq:B.2}
r_j=\frac{2\gamma d}{s}-\sum_{i>j}b_i,
\qquad
\rho=qr_m+\tau d .
\end{equation}
For the three types of pairs in Lemma~\ref{lem:separation}, we have
\[
\begin{aligned}
 P_{i,0}-P_{i-1,0}&=b_i e_0,\\
 P_{j,1}-P_{j,0}&=sr_je_{\alpha+\pi/2},\\
 Q_0^--P_{m,0}&=d(\tau e_\alpha+\gamma e_{\alpha+\pi/2}).
\end{aligned}
\]
Since $\dot\tau=\dot\gamma=0$, the relative velocities are
$\dot b_i n$, $s\dot r_j n$ and $\dot d\,n$, respectively.
We write the normal fluxes as
\[
\int_{D_{aa'}}n\cdot T(u)n\,dS=
\begin{cases}
-\Phi_i,& |a'-a|=b_i\quad\text{on a spoke},\\
-\Psi_j,& |a'-a|=a_j\le1.05d\quad\text{on ring }j,\\
 F_{+-},& \text{for a mixed pair},
\end{cases}
\]
where, by Proposition~\ref{prop:A.1}, we know that
\[
\Phi_i\asymp H(b_i),\qquad \Psi_j\asymp H(a_j)\quad(a_j\le1.05d),
\qquad F_{+-}\asymp H(d).
\]
Put $\Psi_j=0$ if $a_j>1.05d$. The reflection $R\sigma_2$ fixes $Q_0^-$
and interchanges $P_{m,0}$ and $P_{m,1}$. Hence rotations give $k$ copies
of each spoke and angular pair and $2k$ copies of the mixed pair.
By \eqref{eq:B.1}, the disks contribute to $-D_x(\xi)/k$ the sum
\begin{equation}\label{eq:B.face-sum}
2F_{+-}\dot d-\sum_{i=1}^m\Phi_i\dot b_i
-s\sum_{j=0}^m\Psi_j\dot r_j .
\end{equation}

By \eqref{eq:2.7}--\eqref{eq:2.9}, $\Lambda\ge1$ and \eqref{eq:A.3}, we have
\[
 e^{-0.02\sqrt\mu d}\le m^{-4-\Lambda C_*},\qquad
 \frac{H(d+X)}{H(d)}
 \ge\frac d{d+X}e^{-\sqrt\Lambda X}
 \ge\tfrac12m^{-\Lambda C_*}.
\]
Hence, by Proposition~\ref{prop:A.1}(3), we have that for every $a$,
\[
\int_{\partial V_a\setminus\bigcup_{a'}D_{aa'}}|T(u)|\,dS
\le Ce^{-0.02\sqrt\mu d}H(d)\le Cm^{-4}H(d+X),
\]
where the union is taken over the disks in Lemma~\ref{lem:separation}.
Differentiating \eqref{eq:B.2}, we obtain
\[
\begin{aligned}
\dot r_j&=\frac{2\gamma}{s}\dot d-\sum_{i>j}\dot b_i,\qquad
\dot\rho=\left(\frac{2q\gamma}{s}+\tau\right)\dot d,\\
\frac1k\sum_a|\dot a|
&=\sum_{j=0}^m|\dot r_j|+|\dot\rho|
 \le C m^2|\dot d|+\sum_{i=1}^m i|\dot b_i|.
\end{aligned}
\]
Consequently, the remaining part of $-D_x(\xi)/k$ is bounded in absolute value by
\[
CH(d+X)\left(m^{-2}|\dot d|+m^{-3}\sum_{i=1}^m|\dot b_i|\right).
\]
Using
\[
 -s\sum_{j=0}^m\Psi_j\dot r_j
 =-2\gamma\dot d\sum_{j=0}^m\Psi_j
   +s\sum_{i=1}^m\dot b_i\sum_{j<i}\Psi_j
\]
in \eqref{eq:B.face-sum}, we obtain
\begin{equation}\label{eq:B.3}
-\frac1kD_x(\xi)=R_0\dot d+\sum_{i=1}^mR_i\dot b_i
\qquad(\dot\tau=0),
\end{equation}
\begin{equation}\label{eq:B.4}
\begin{aligned}
R_0&=2F_{+-}-2\gamma\sum_{j=0}^m\Psi_j
     +O(m^{-2}H(d+X)),\\
R_i&=s\sum_{j<i}\Psi_j-\Phi_i
     +O(m^{-3}H(d+X))\qquad(1\le i\le m).
\end{aligned}
\end{equation}

\textbf{Step 2. Signs on the faces.}
From Section~\ref{sec:symmetry}, we know that
\[
a_0=d+X,\qquad jsd\le a_j-a_0=s\sum_{i=1}^j b_i\le1.01jsd,
\qquad sd\to0,\quad msd\to\infty .
\]
We claim that
\begin{equation}\label{eq:B.5}
\sum_{j=0}^m\Psi_j\asymp\frac{H(d+X)}{sd}.
\end{equation}
Indeed, by \eqref{eq:A.3}, one has
\[
\sum_{j=0}^m\Psi_j
\le CH(a_0)\sum_{j=0}^{\infty}e^{-\sqrt\mu jsd}
=\frac{CH(a_0)}{1-e^{-\sqrt\mu sd}}\le C\frac{H(a_0)}{sd}.
\]
For $0\le j\le\lfloor1/(sd)\rfloor\le m$ and sufficiently large $m$, we have
\[
 a_j\le a_0+1.01<1.05d,\quad
 \Psi_j\ge cH(a_j)\ge c\frac{a_0}{a_0+1.01}e^{-1.01\sqrt\Lambda}H(a_0).
\]
Summing these terms gives the reverse inequality.

\emph{The $X$-faces.} By \eqref{eq:A.3}, \eqref{eq:B.5} and
$s\asymp m^{-1}$, $d\asymp\log m$, we deduce that
\[
 \frac{\gamma\sum_j\Psi_j}{F_{+-}}
 \asymp\frac m d\frac{H(d+X)}{H(d)}
 \begin{cases}
 \displaystyle\ge c\,m^{1-\sqrt\Lambda c_*}/d\to\infty,&X=c_*\log m,\\[2pt]
 \displaystyle\le C\,m^{1-\sqrt\mu C_*}/d\to0,&X=C_*\log m .
 \end{cases}
\]
Here $\sqrt\Lambda c_*=1/(4\sqrt\Lambda)\le1/4$ and $\sqrt\mu C_*=4$.
Since $H(d+X)\le H(d)\asymp F_{+-}$, \eqref{eq:B.4} yields
\[
 \frac{R_0}{2F_{+-}}=1-\frac{\gamma\sum_j\Psi_j}{F_{+-}}+O(m^{-2})
 \longrightarrow
 \begin{cases}
 -\infty,&X=c_*\log m,\\
 1,&X=C_*\log m .
 \end{cases}
\]

\emph{The $Y_i$-faces.} For $1\le i\le m$, by \eqref{eq:B.5}, we have
\[
\frac c m H(d+X)\le s\Psi_0\le s\sum_{j<i}\Psi_j
\le s\sum_{j=0}^m\Psi_j\le\frac C d H(d+X).
\]
If $Y_i=c_*\log m$, then $Y_i\le X$. Hence
\[
\Phi_i\ge cH(d+Y_i)\ge cH(d+X),\qquad
\frac{R_i}{\Phi_i}
\le -1+\frac C d+\frac C{m^3}<0 .
\]
If $Y_i=2C_*\log m$, then $Y_i-X\ge C_*\log m$, and \eqref{eq:A.3} gives
\[
\begin{aligned}
\frac{\Phi_i}{s\sum_{j<i}\Psi_j}
&\le Cm\frac{H(d+Y_i)}{H(d+X)}
\le Cm e^{-\sqrt\mu(Y_i-X)}
\le Cm^{1-\sqrt\mu C_*}=Cm^{-3},\\
\frac{R_i}{s\sum_{j<i}\Psi_j}
&\ge 1-Cm^{-3}-Cm^{-2}>0 .
\end{aligned}
\]

\textbf{Step 3. A common descent direction.}
Suppose that $X$ or at least one $Y_i$ lies at an endpoint. Take
\[
\dot X=sR_0,\qquad \dot Y_i=R_i\quad(1\le i\le m),\qquad \dot\tau=0 .
\]
By Step~2, $\xi\cdot\nu>0$ on every active $X$- or $Y_i$-face, and
$\xi\cdot\nu=0$ on any active $\tau$-face. Since $\dot\delta=0$,
\eqref{eq:2.8} gives
\[
\delta\dot d=\dot X+s\sum_{i=1}^m\dot Y_i
=s\left(R_0+\sum_{i=1}^mR_i\right),\qquad
\dot b_i=\dot d+R_i .
\]
Substituting into \eqref{eq:B.3}, and using $\delta>0$ and
$(R_0,\ldots,R_m)\ne0$, we obtain
\begin{equation}\label{eq:B.6}
 -\frac1kD_x(\xi)
 =\frac{s}{\delta}\left(R_0+\sum_{i=1}^mR_i\right)^2
 +\sum_{i=1}^mR_i^2>0.
\end{equation}

Next suppose that $|\tau|=\varepsilon$ and that all other coordinates are interior.
Take
\[
\dot r_0=\cdots=\dot r_m=0,\qquad \dot t=\operatorname{sgn}\tau .
\]
Using $D=sr_m/2$, $d^2=D^2+t^2$ and $\tau=t/d$, we obtain
\[
\begin{aligned}
\dot D&=0,\qquad \dot d=\frac{t\dot t}{d}=\varepsilon,\qquad
 \dot X=\dot Y_i=-\varepsilon,\\
\dot\tau&=\frac{\dot t-\tau\dot d}{d}
 =\frac{\gamma^2}{d}\operatorname{sgn}\tau,\qquad
 \xi\cdot\nu=(\operatorname{sgn}\tau)\dot\tau=\frac{\gamma^2}{d}>0 .
\end{aligned}
\]
Only the $k$ negative centers move, each with unit speed.
On the disk oriented from $P_{m,0}$ to $Q_0^-$,
\[
 n=\tau e_\alpha+\gamma e_{\alpha+\pi/2},\qquad
 \dot Q_0^--\dot P_{m,0}=(\operatorname{sgn}\tau)e_\alpha,\qquad
 n\cdot(\dot Q_0^--\dot P_{m,0})=\varepsilon .
\]
By Proposition~\ref{prop:A.1}(2), the vector flux is
$F_{+-}n+o(H(d))$. Summing \eqref{eq:B.1} over the $2k$ mixed pairs
and applying the per-cell remainder bound from Step~1, we obtain
\[
\begin{aligned}
-\frac1kD_x(\xi)
&=2\varepsilon F_{+-}+o(H(d))+O(m^{-4}H(d+X))\\
&\ge \bigl(2c\varepsilon-o(1)-Cm^{-4}\bigr)H(d)>0
\end{aligned}
\]
for all sufficiently large $m$, since $\varepsilon>0$ is fixed.
\end{proof}

\noindent\textbf{Declaration of generative AI and AI-assisted technologies in the writing process.}
During the preparation of this work, the authors used ChatGPT-6.3 Astra to assist with calculations, review mathematical arguments and edit the language, including grammar and spelling. After using this tool, the authors reviewed and edited the content as needed and take full responsibility for the content of the published article.

\end{document}